%% file: main_short.tex
\documentclass[journal]{IEEEtran}

\usepackage{amsmath,amssymb,amsthm}
\usepackage{graphicx}
\usepackage{cite}
\usepackage{url}
\usepackage{booktabs}
\usepackage{algorithm}
\usepackage{algpseudocode}
\usepackage{xcolor}

\graphicspath{{figures/}}

\newtheorem{theorem}{Theorem}
\newtheorem{proposition}{Proposition}
\newtheorem{lemma}{Lemma}

\theoremstyle{definition}
\newtheorem{definition}{Definition}

\newcommand{\bx}{\boldsymbol{x}}
\newcommand{\by}{\boldsymbol{y}}
\newcommand{\bz}{\boldsymbol{z}}
\newcommand{\bq}{\boldsymbol{q}}
\newcommand{\bc}{\boldsymbol{c}}
\newcommand{\bb}{\boldsymbol{b}}
\newcommand{\bu}{\boldsymbol{u}}
\newcommand{\bv}{\boldsymbol{v}}
\newcommand{\bs}{\boldsymbol{s}}
\newcommand{\bt}{\boldsymbol{t}}
\newcommand{\bh}{\boldsymbol{h}}
\newcommand{\bg}{\boldsymbol{g}}
\newcommand{\be}{\boldsymbol{e}}
\newcommand{\bX}{\boldsymbol{X}}
\newcommand{\bW}{\boldsymbol{W}}
\newcommand{\bQ}{\boldsymbol{Q}}
\newcommand{\bZ}{\boldsymbol{Z}}
\newcommand{\bY}{\boldsymbol{Y}}
\newcommand{\bH}{\boldsymbol{H}}
\newcommand{\bG}{\boldsymbol{G}}
\newcommand{\bB}{\boldsymbol{B}}
\newcommand{\bI}{\boldsymbol{I}}
\newcommand{\bU}{\boldsymbol{U}}
\newcommand{\bV}{\boldsymbol{V}}
\newcommand{\bD}{\boldsymbol{D}}

\newcommand{\bPhi}{\boldsymbol{\Phi}}
\newcommand{\bPi}{\boldsymbol{\Pi}}
\newcommand{\bvphi}{\boldsymbol{\varphi}}
\newcommand{\blam}{\boldsymbol{\lambda}}
\newcommand{\bSigma}{\boldsymbol{\Sigma}}
\newcommand{\bzero}{\boldsymbol{0}}

\newcommand{\A}{\mathcal{A}}
\newcommand{\Aq}{\mathcal{A}_{Q}}
\newcommand{\Lc}{\mathcal{L}}
\newcommand{\T}{\mathcal{T}}

\newcommand{\Bs}{\mathfrak{B}}
\newcommand{\Tg}{\mathsf{T}}
\newcommand{\Tsp}{\mathbb{T}}
\newcommand{\Kg}{\mathsf{K}}
\newcommand{\Sym}{\mathbb{S}}
\newcommand{\C}{\mathbb{C}}
\newcommand{\R}{\mathbb{R}}
\newcommand{\Z}{\mathbb{Z}}
\newcommand{\Dset}{\mathcal{D}}
\newcommand{\Wset}{\mathcal{W}}
\newcommand{\tr}{\operatorname{tr}}
\newcommand{\sgn}{\operatorname{sgn}}
\newcommand{\re}{\operatorname{Re}}
\newcommand{\diag}{\operatorname{diag}}
\newcommand{\lead}{\operatorname{lead}}
\newcommand{\sym}{\operatorname{sym}}

\newcommand{\dist}{\operatorname{dist}}

\newcommand{\inner}[2]{\langle #1,#2\rangle}
\newcommand{\frogx}{\textit{FROGx}}

\input{figures/numbers}

\providecommand{\BenchSetFROGxSuccess}{\textcolor{red}{??}}
\providecommand{\BenchSetPCGPSuccess}{\textcolor{red}{??}}
\providecommand{\BenchSetTrials}{\textcolor{red}{??}}
\providecommand{\BenchSynFROGxMedian}{\textcolor{red}{??}}
\providecommand{\BenchSynFROGxSuccess}{\textcolor{red}{??}}
\providecommand{\BenchSynFailMisfit}{\textcolor{red}{??}}
\providecommand{\BenchSynGoodMisfit}{\textcolor{red}{??}}
\providecommand{\BenchSynPCGPMedian}{\textcolor{red}{??}}
\providecommand{\BenchSynPCGPSuccess}{\textcolor{red}{??}}
\providecommand{\BenchSynPCGPTime}{\textcolor{red}{??}}
\providecommand{\BenchSynTime}{\textcolor{red}{??}}
\providecommand{\BenchSynTrials}{\textcolor{red}{??}}
\providecommand{\ExErr}{\textcolor{red}{??}}

\providecommand{\IncSuccessEight}{\textcolor{red}{??}}
\providecommand{\IncSuccessFive}{\textcolor{red}{??}}
\providecommand{\IncSuccessFour}{\textcolor{red}{??}}
\providecommand{\IncSuccessOne}{\textcolor{red}{??}}
\providecommand{\IncSuccessSeven}{\textcolor{red}{??}}
\providecommand{\IncSuccessSix}{\textcolor{red}{??}}
\providecommand{\IncSuccessThree}{\textcolor{red}{??}}
\providecommand{\IncSuccessTwo}{\textcolor{red}{??}}
\providecommand{\IncTrials}{\textcolor{red}{??}}
\providecommand{\InjDim}{\textcolor{red}{??}}
\providecommand{\NoiseFortyFROGx}{\textcolor{red}{??}}
\providecommand{\NoiseFortyPCGP}{\textcolor{red}{??}}
\providecommand{\NoiseTenFROGx}{\textcolor{red}{??}}
\providecommand{\NoiseTenPCGP}{\textcolor{red}{??}}
\providecommand{\NoiseThirtyFROGx}{\textcolor{red}{??}}
\providecommand{\NoiseThirtyPCGP}{\textcolor{red}{??}}
\providecommand{\NoiseTrials}{\textcolor{red}{??}}
\providecommand{\NoiseTwentyFROGx}{\textcolor{red}{??}}
\providecommand{\NoiseTwentyPCGP}{\textcolor{red}{??}}
\providecommand{\TBPSetMax}{\textcolor{red}{??}}
\providecommand{\TBPSetMed}{\textcolor{red}{??}}
\providecommand{\TBPSetMin}{\textcolor{red}{??}}
\providecommand{\TBPSynMax}{\textcolor{red}{??}}
\providecommand{\TBPSynMed}{\textcolor{red}{??}}
\providecommand{\TBPSynMin}{\textcolor{red}{??}}
\providecommand{\ExBErr}{\textcolor{red}{??}}

\providecommand{\CvxN}{\textcolor{red}{??}}
\providecommand{\CvxPulses}{\textcolor{red}{??}}

\providecommand{\CvxDeltaMax}{\textcolor{red}{??}}
\providecommand{\CvxSuccessSmall}{\textcolor{red}{??}}

\providecommand{\CvxSuccessCount}{\textcolor{red}{??}}

\providecommand{\CvxGmax}{\textcolor{red}{??}}
\providecommand{\CvxGmin}{\textcolor{red}{??}}
\providecommand{\CvxTangent}{\textcolor{red}{??}}
\providecommand{\CvxMedianP}{\textcolor{red}{??}}

\providecommand{\CvxMedianFROGx}{\textcolor{red}{??}}
\providecommand{\CvxFROGxSuccess}{\textcolor{red}{??}}
\providecommand{\CvxFailGmin}{\textcolor{red}{??}}
\providecommand{\CvxFailCount}{\textcolor{red}{??}}
\input{figures/numbers_short}


\begin{document}

\title{Convex Phase Retrieval for\\ Frequency-Resolved Optical Gating}

\author{Samuel~Pinilla,~\IEEEmembership{Member,~IEEE}
\thanks{S. Pinilla is with Diamond Light Source, Harwell Science Campus, Chilton-Didcot
OX11 0DE, U.K. (e-mail: spinilla@ieee.org).}}

\markboth{IEEE Transactions on Signal Processing}
{Pinilla: Convex Phase Retrieval for Frequency-Resolved Optical Gating}

\maketitle

\begin{abstract}
Frequency-resolved optical gating (FROG) measures an ultrashort laser pulse through its trace, the spectrogram of the pulse gated by a delayed replica of itself. Recovering the pulse is a phase retrieval problem. Existing solvers are non-convex: they have no guarantee of reaching the pulse, and their outputs depend on the starting point. This paper places second-harmonic FROG retrieval in a convex framework with recovery guarantees. Lifting the pulse to the complex symmetric matrix $\bx\bx^\Tg$ turns each trace sample into the magnitude of a linear functional. Restricted to the pulse band, recovery becomes a convex program. We prove that dual certificates guarantee exact recovery for this lift, which is not positive semidefinite. To our knowledge, these are the first conditions under which a convex program provably recovers a pulse from its FROG trace. We also show that a half-band modulation is a trivial ambiguity, and identify sign patterns that are ambiguities of decimated traces. We measure the error of an estimate by its distance to these ambiguities. The proposed algorithm, \frogx{}, combines a relaxed-averaged-reflections initialization, a convex program and a local polish. Experiments show that \frogx{} recovers most band-limited pulses from complete traces and from traces with most delays removed. Its accuracy degrades gracefully with noise, and it succeeds more often than principal-component generalized projections. The code is available at \texttt{\url{https://github.com/samuelpinilla/convexFROG}}.
\end{abstract}


\section{Introduction}

\IEEEPARstart{U}{ltrashort} laser pulses are too short for any detector, so they are measured by letting the pulse interact with itself in a nonlinear medium~\cite{trebino2000book}. Frequency-resolved optical gating (FROG)~\cite{kane1993frog,trebino1997rsi} spectrally resolves the product of the pulse with a delayed replica. In its second-harmonic-generation (SHG) form~\cite{delong1994shg}, the FROG trace of $\bx\in\C^N$ is
\begin{equation}
	\bZ[p,k] = \Big|\sum_{n=0}^{N-1}\bx[n]\,\bx[n+pL]\,e^{-2\pi i nk/N}\Big|^2,
	\label{eq:trace}
\end{equation}
with $k=0,\dots,N-1$, $p=0,\dots,J-1$, $J=\lceil N/L\rceil$ and indices modulo $N$~\cite{pinilla2019frog}. $L=1$ gives the complete trace, and $L>1$ keeps every $L$-th delay. Retrieving $\bx$ from this quartic, phaseless trace is a bivariate phase retrieval (PR) problem~\cite{shechtman2015,bendory2017uniqueness}, related to the short-time Fourier~\cite{jaganathan2016stft,bendory2018stft} and ambiguity-function~\cite{pinilla2024iaae,pinilla2025wavemax} problems.

FROG retrieval has been solved iteratively since its introduction: by generalized projections~\cite{delong1994gp} and their principal-components variant, PCGP~\cite{kane1999pcgp,kane2008pcgp}; by ptychographic engines~\cite{sidorenko2016ptych,ding2025multigrid}; by retrieved-amplitude multi-grid starts~\cite{jafari2019shg,jafari2019pgtg,jafari2020noisy}; by nonlinear least squares in COPRA~\cite{geib2019copra}; and by block stochastic gradients on a smoothed amplitude loss~\cite{pinilla2019frog,pinilla2018smoothing,pinilla2018ssp}, which also handle traces measured at every $L$-th delay but converge only to a critical point. Reliable retrieval also matters because the trace mismatch is used to detect unstable pulse trains~\cite{jafari2022instability,trebino2020reliable,escoto2019artifact}.

For almost all band-limited pulses with a known band, the SHG trace determines the pulse up to a global phase, a time shift and a conjugate reflection, even when only every $L$-th delay is measured~\cite{bendory2017uniqueness,bendory2020frog,bendory2020blind}. All the algorithms above are non-convex, however. They can stagnate, so reliable retrieval needs restarts or many parallel starts~\cite{jafari2019shg,ding2025multigrid}. Their success is judged by the trace error~\cite{trebino2000book,geib2019copra}, which measures how well the estimate reproduces the data, not how close it is to the pulse. Without a certificate of global optimality, their output is checked only by the trace error~\cite{pinilla2024invex}, a concern shared by other phaseless problems~\cite{pinilla2023bispectrum,pinilla2021asilomar,jerez2020detection}. Convex lifting~\cite{candes2013phaselift,candes2013matrixcompletion,waldspurger2015phasecut} provides such certificates for quadratic~\cite{candes2015cdp,gross2017cdp,guerrero2020guarantees,bacca2020superres,pinilla2023spm,li2013sparse} and ambiguity-function~\cite{pinilla2021wavemax,pinilla2025wavemax} measurements. It does not apply to~\eqref{eq:trace} directly: the trace is quartic, and its natural lift $\bx\bx^\Tg$ is complex symmetric, not positive semidefinite.

This paper fills that gap. Its contributions are: (i) a half-band modulation and sign patterns of decimated traces as trivial ambiguities of~\eqref{eq:trace} (Section~\ref{sec:model}); (ii) a formalization of the standard invariant error~\cite{geib2019copra}, computed by the fast Fourier transform (Section~\ref{sec:metric}); (iii) a complex symmetric in-band lift, in which each trace sample is the magnitude of a linear functional of one diagonal (Section~\ref{sec:lift}); (iv) a convex program over a nuclear-norm ball, with exact and approximate dual certificates for exact recovery; (v) \frogx{}, which runs relaxed averaged alternating reflections~\cite{luke2005raar} in the lift, proximal gradient steps and a local polish (Section~\ref{sec:alg}); and (vi) experiments on complete, decimated and noisy traces, with a comparison with PCGP (Section~\ref{sec:exp}). The code~\cite{frogx} is built on \textit{invexapi}~\cite{invexapi}.

\emph{Notation:} $\bx[n]$ is the $n$th entry of $\bx$, with indices modulo $N$, and $N$ is even. $\hat\bx[k]=\sum_n\bx[n]e^{-2\pi i nk/N}$ is the discrete Fourier transform (DFT), and the wide hat denotes the DFT of an expression, as in $\widehat{\bx\odot\bq}$. $\overline{\cdot}$, $(\cdot)^\Tg$ and $(\cdot)^H$ are conjugate, transpose and conjugate transpose. $\Sym^B=\{\bW\in\C^{B\times B}:\bW=\bW^\Tg\}$, and matrix spaces carry the real inner product $\inner{\bU}{\bV} = \re\tr(\bU^H\bV)$. $\|\cdot\|_F$, $\|\cdot\|_*$ and $\|\cdot\|_2$ are the Frobenius, nuclear and spectral norms, $\odot$ is the entrywise product, $\sgn(z)=z/|z|$ with $\sgn(0)=0$, and vector inequalities hold entrywise. $\sym(\bV)=\frac12(\bV+\bV^\Tg)$, and $P_{\mathbb V}$ projects orthogonally onto a subspace $\mathbb V$.

\section{Problem Formulation}\label{sec:model}

The trace does not change under certain transformations of $\bx$, the trivial ambiguities, so $\bx$ can be recovered only up to them. This section recalls the known ambiguities, adds two more, and shows how the trace locates the band.

Let $\Dset_L=\{pL:p=0,\dots,J-1\}$ be the measured delays, $(\bPhi_\tau\bx)[n]=\bx[n+\tau]$ the cyclic advance, and $\bg_\tau = \bx\odot\bPhi_\tau\bx$ the gated signal. Then $\bZ[\tau,k]=|\hat\bg_\tau[k]|^2$ for $\tau\in\Dset_L$, with $m=NJ$ samples, and $\bZ_{\bq}$ is the trace of $\bq$. The results of this section hold for any delay set $\Dset\subseteq\Z_N$ unless $L$ is stated.

\begin{definition}[\cite{pinilla2019frog}]\label{def:band}
	A signal $\bx\in\C^N$ is $B$-band-limited if $\hat\bx[k]=0$ outside $B$ consecutive bins $k_0,k_0+1,\dots,k_0+B-1$, with indices modulo $N$. These bins form the band of $\bx$. We denote by $\Bs$ the set of $N/2$-band-limited signals.
\end{definition}

The bound $B\le N/2$ is a sampling condition, not a restriction on the pulse. Each $\hat\bg_\tau$ is a cyclic convolution of two spectra on the band, so it lies on the $2B-1$ bins $2k_0,\dots,2k_0+2B-2$. These fit on the grid without aliasing only if $B\le N/2$, that is, if the grid resolves the second-harmonic field~\cite{trebino2000book}.

For $\bx\in\Bs$, let $\kappa(k)$ be the representative of a band bin $k$ among $k_0,\dots,k_0+B-1$. The band-limited translation by $a\in\R$ is $\widehat{S_a\bx}[k] = e^{-2\pi i\kappa(k)a/N}\hat\bx[k]$; for integer $a$, it is the cyclic shift $\bx[n-a]$. The conjugate reflection is $(C\bx)[n]=\overline{\bx[-n]}$, and the half-band modulation $(M\bx)[n]=(-1)^n\bx[n]$ moves the spectrum by $N/2$ bins.

\begin{proposition}[\cite{bendory2017uniqueness,pinilla2019frog}]\label{prop:known}
	Let $\bx\in\C^N$. The following signals have the same trace~\eqref{eq:trace} as $\bx$, for every $L$:
	\begin{description}
		\item[T1] the rotated signal $e^{i\psi}\bx$ for some $\psi\in\R$;
		\item[T2] the translated signal $\bx[n-a]$ for some $a\in\Z$;
		\item[T3] the conjugate-reflected signal $C\bx$.
	\end{description}
	If $\bx\in\Bs$, the translation is continuous: T2 holds with $S_a\bx$ for every $a\in\R$.
\end{proposition}

\begin{proposition}\label{prop:ambiguities}
	Let $\bx\in\C^N$. Then
	\begin{description}
		\item[T4] the half-band modulated signal $M\bx$ has the same trace as $\bx$ for every $L$.
	\end{description}
	Moreover, with $g=\gcd(L,N)$,
	\begin{description}
		\item[T5] $\bs\odot\bx$ has the same trace as $\bx$ for every $\bs\in\{\pm1\}^N$ with $\bs[n+L]=\chi\,\bs[n]$ for all $n\in\Z_N$, where $\chi\in\{\pm1\}$ and $\chi^{N/g}=1$.
	\end{description}
\end{proposition}

\begin{IEEEproof}
	See Appendix~\ref{app:ambiguities}.
\end{IEEEproof}

T4 is the case $k_0=N/2$ of a modulation ambiguity of blind FROG~\cite[Prop.~1]{bendory2017uniqueness}, absent from the usual SHG lists~\cite{bendory2020frog,pinilla2019frog}. It maps $\Bs$ to itself, so a uniqueness result over band-limited pulses with an unknown band must include it. T5, the self-gated analog of raster-scan ambiguities in blind ptychography, multiplies row $pL$ by $\chi^p$. Patterns with $\chi=1$ have period $g$, and those with $\chi=-1$, which exist when $N/g$ is even, have period $2g$. For $g=1$, and for $\chi=1$ with $g=2$, they reduce to $\pm\boldsymbol1$ and $\pm M\boldsymbol1$, that is, to T1 and T4. Non-trivial patterns thus exist when $g\ge3$, or when $g=2$ and $4$ divides $N$; for $N=128$, at $L=2,4,6,8$. Their spectrum has a frequency outside $\{0,N/2\}$, so multiplying $\bx$ adds shifted copies of $\hat\bx$, and $\bs\odot\bx\notin\Bs$ for almost every $\bx$, consistent with~\cite{bendory2020frog}. A band constraint thus excludes T5, and the problem is to find $\bx\in\Bs$ from $\bZ$ up to T1--T4.

The trace locates the band. Each row $\bZ[\tau,\cdot]$ vanishes outside $\{2k_0,\dots,2k_0+2B-2\}$, so the band is taken as the cyclic window of $2B-1$ bins with most of the energy of the frequency marginal $\boldsymbol\eta[k]=\sum_{\tau\in\Dset}\bZ[\tau,k]$~\cite{trebino2000book}, with $B=N/2$ by default. When $\boldsymbol\eta$ is nonzero on the window, it fixes $k_0$ modulo $N/2$, that is, the band up to T4.

\section{A Metric of Success}\label{sec:metric}

Since $\bx\in\Bs$ is recoverable at best up to T1--T4, an estimate should be judged by its distance to the ambiguity set
\begin{equation}
	\T(\bx)=\big\{e^{i\psi}S_aC^\varepsilon M^h\bx:\ \psi,a\in\R,\ \varepsilon,h\in\{0,1\}\big\}.
	\label{eq:group}
\end{equation}
T5 is omitted because it leaves $\Bs$. Pulse errors modulo linear spectral phase and time reversal are standard~\cite{geib2019copra}; $\T(\bx)$ adds T4. The trace error~\cite{trebino2000book,geib2019copra} and the distance between square-root traces~\cite{pinilla2019frog} compare traces instead. A small trace error implies a small pulse error only where the trace determines the pulse.

\begin{definition}\label{def:dist}
	For $\bx\in\Bs$ and $\bq\in\C^N$, $\dist(\bx,\bq) = \min_{\bz\in\T(\bx)}\|\bq-\bz\|_2$, and the relative error of an estimate $\bq$ is $\dist(\bx,\bq)/\|\bx\|_2$. A recovery is \emph{successful} when its relative error is below $10^{-3}$.
\end{definition}

\begin{theorem}\label{thm:metric}
	Let $\bx\in\Bs$.
	\begin{enumerate}
		\item[(i)] $\T(\bx)$ is compact, so the minimum in Definition~\ref{def:dist} is attained, and $|\dist(\bx,\bq)-\dist(\bx,\bq')|\le\|\bq-\bq'\|_2$.
		\item[(ii)] $\T(\bz)=\T(\bx)$ and $\dist(\bz,\bq)=\dist(\bx,\bq)$ for every $\bz\in\T(\bx)$.
		\item[(iii)] With $\bz_{a,\varepsilon,h}=M^hS_aC^\varepsilon\bx$ and $f_{\varepsilon,h}(a) = |\bz_{a,\varepsilon,h}^H\bq|$,
		\begin{equation}
			\dist(\bx,\bq)^2 = \|\bx\|_2^2+\|\bq\|_2^2 - 2\max_{\varepsilon,h}\ \max_{a\in[0,N)} f_{\varepsilon,h}(a),
			\label{eq:dist-closed}
		\end{equation}
		the optimal phase is $\psi = \arg(\bz_{a,\varepsilon,h}^H\bq)$, and each $f_{\varepsilon,h}$ is the modulus of a trigonometric polynomial in $a$ whose integer samples form a cyclic cross-correlation.
	\end{enumerate}
\end{theorem}

\begin{IEEEproof}
	See Appendix~\ref{app:metric}.
\end{IEEEproof}

By items (i) and (ii), the error does not depend on which member of $\T(\bx)$ is the truth, and it vanishes exactly on $\T(\bx)$. Since the trace determines almost every band-limited pulse with a fixed band up to T1--T3~\cite{bendory2017uniqueness,bendory2020frog}, adding T4 makes the distance zero exactly for the band-limited estimates with the right trace. By item (iii), the four cross-correlations are computed by the FFT, the best integer shift is refined by a bounded search within one sample, and the phase is in closed form. The refinement is local, so the computed value bounds $\dist$ from above.

\section{Lifting and a Convex Program}\label{sec:lift}

This section lifts the trace to a linear map of $\bx\bx^\Tg$, restricts the lift to the band, which removes T5, and states a convex program with sufficient conditions for recovery.

\subsection{The Complex Symmetric Lift}

Let $\bB_{\tau,k} = \bPhi_\tau^\Tg\diag(e^{-2\pi i nk/N})_{n}$ and $\bX=\bx\bx^\Tg\in\Sym^N$, the outer-product matrix of PCGP~\cite{kane1999pcgp}. The sum in~\eqref{eq:trace} is $\bx^\Tg\bB_{\tau,k}^\Tg\bx$, so
\begin{equation}
  \bZ[\tau,k] = \big|\tr(\bB_{\tau,k}\bX)\big|^2,\qquad \tau\in\Dset_L .
  \label{eq:lifted}
\end{equation}
Let $\A:\Sym^N\to\C^{J\times N}$ stack the functionals $\tr(\bB_{\tau,k}\,\cdot\,)$, so that $\sqrt{\bZ}=|\A(\bx\bx^\Tg)|$. Since~\eqref{eq:trace} has no conjugation, $\bX$ is complex symmetric, not Hermitian, and the positive semidefinite constraint of PhaseLift~\cite{candes2013phaselift} is not available. The rank-one structure is captured instead by the Takagi factorization~\cite{horn2013} $\bW=\bU\bSigma\bU^\Tg$ of $\bW\in\Sym^B$, with $\bU$ unitary and $\bSigma$ the singular values. We write $\lead(\bW)=\sqrt{\sigma_1}\,\bu_1$ for the leading Takagi vector.

\begin{lemma}\label{lem:lift}
Let $d_\tau(\bX)=(\bX[n,n+\tau])_{n}$ denote the $\tau$th cyclic diagonal of $\bX$.
\begin{enumerate}
  \item[(i)] $\tr(\bB_{\tau,k}\bX)=\hat d_\tau(\bX)[k]$: the lifted samples at delay $\tau$ are the DFT of the $\tau$th diagonal of $\bX$.
  \item[(ii)] Each $\bB_{\tau,k}$ is unitary, so $|\tr(\bB_{\tau,k}\bX)|\le\|\bX\|_*$.
  \item[(iii)] $\|\A(\bX)\|_F^2 = N\sum_{\tau\in\Dset_L}\|d_\tau(\bX)\|_2^2\le N\|\bX\|_F^2$, and for $L=1$, $\A^*\A = N\,\mathrm{Id}$ on $\Sym^N$.
  \item[(iv)] For $L=1$, $\sum_{\tau,k}\bZ[\tau,k]=N\|\bx\|_2^4$.
  \item[(v)] $\|\bx\bx^\Tg\|_*=\|\bx\|_2^2$, and $\bx\bx^\Tg=\bq\bq^\Tg$ if and only if $\bq=\pm\bx$.
\end{enumerate}
\end{lemma}

\begin{IEEEproof}
See Appendix~\ref{app:lift}.
\end{IEEEproof}

By item (i) and the symmetry of $\bX$, the trace measures $\bX$ only on the diagonals $\Dset_L\cup(-\Dset_L)$. For $L>1$ these are not all the diagonals, and $\A$ has a null space on $\Sym^N$.

\subsection{The In-Band Lift}

Let $\Wset=\{k_0,\dots,k_0+B-1\}$ be the band, and let $\bQ\in\C^{N\times B}$ hold the orthonormal DFT columns $e^{2\pi i nk/N}/\sqrt N$, $k\in\Wset$. Then $\bx=\bQ\bc$ with $\bc=\bQ^H\bx$, $\|\bc\|_2=\|\bx\|_2$, and $\bx\bx^\Tg=\bQ\bW_\star\bQ^\Tg$ with $\bW_\star=\bc\bc^\Tg\in\Sym^B$. The in-band lift is
\begin{equation}
  \Aq(\bW) = \A(\bQ\bW\bQ^\Tg),\qquad \bW\in\Sym^B.
  \label{eq:inband}
\end{equation}
It has $B(B+1)/2$ complex unknowns instead of $N(N+1)/2$, preserves the nuclear norm, and removes every T5 pattern that leaves the band. For decimated traces, $\Aq$ can still have a null space (Section~\ref{sec:exp}). This does not prevent recovery, since only rank-one matrices are sought; what matters is the behavior of $\Aq$ near $\bW_\star$.

\subsection{Convex Program and Recovery Guarantees}\label{sec:convex}

Let $\bb=\sqrt{\bZ}$, $\rho=\|\bx\|_2^2$, and let the \emph{anchor} $\bW_0\in\Sym^B$ be a rank-one estimate of $\bW_\star$ computed from the data (Section~\ref{sec:init}). Following~\cite{pinilla2025wavemax}, we relax $|\Aq(\bW)|=\bb$ to inequalities, bound the nuclear norm, and seek the feasible matrix best aligned with the anchor:
\begin{equation}
  \underset{\bW\in\Sym^B}{\text{maximize}}\ \ \inner{\bW_0}{\bW}
  \ \ \text{subject to}\ \ |\Aq(\bW)|\le\bb,\ \ \|\bW\|_*\le\rho .
  \tag{P}\label{eq:P}
\end{equation}
Each constraint is a second-order cone, and the nuclear-norm ball is convex and compact, so~\eqref{eq:P} is a convex program with a maximizer. The ball replaces the positive semidefinite cone of~\cite{candes2013phaselift,pinilla2025wavemax} and bounds every direction, including the null space of $\Aq$. The theorems take $\rho$ exact, as it is for $L=1$ by Lemma~\ref{lem:lift}(iv). For $L>1$ it is estimated (Section~\ref{sec:alg}), and an underestimate makes $\bW_\star$ infeasible.

The lift of every member of $\T(\bx)$ that stays in the band (T1--T3) is feasible with every constraint active. The anchor selects one, and we take $\bW_\star$ to be the one closest to $\bW_0$. Write $\bW_\star=\rho\,\bu\bu^\Tg$ with $\bu=\bc/\|\bc\|_2$. The tangent space of the rank-one symmetric matrices at $\bW_\star$,
\begin{equation}
  \Tsp=\{\bc\bh^\Tg+\bh\bc^\Tg:\bh\in\C^B\},
\end{equation}
is a real subspace of $\Sym^B$ of dimension $2B$, with orthogonal complement $\Tsp^\perp=\{\bPi\bH\bPi^\Tg:\bH\in\Sym^B\}$, $\bPi=\bI-\bu\bu^H$ (Appendix~\ref{app:convex}). Let $\bvphi=\sgn(\Aq(\bW_\star))$ and define the real-linear map
\begin{equation}
  \Lc(\bH) = \re\big(\overline{\bvphi}\odot\Aq(\bH)\big)\in\R^m,
\end{equation}
with adjoint $\Lc^*$. Then $\Lc(\bW_\star)=\bb$, and $\Lc(\bW)\le|\Aq(\bW)|\le\bb$ for every feasible $\bW$. T1 and T2 move $\bW_\star$ along feasible rank-one curves on which $|\Aq|$ is constant, so their tangents lie in $\Kg=\Tsp\cap\ker\Lc$. Injectivity can only be asked on $\Tsp'=\Tsp\cap\Kg^\perp$, which leads to the constants
\begin{align}
  \alpha&=\min_{\bH\in\Tsp',\ \|\bH\|_F=1}\|\Lc(\bH)\|_1,\\
  \gamma&=\max_{\bH\in\Sym^B,\ \|\bH\|_*\le1}\|\Lc(\bH)\|_1\le\sqrt{Nm},
\end{align}
where the bound on $\gamma$ follows from Lemma~\ref{lem:lift}(iii).

\begin{theorem}\label{thm:exact}
If there are $\blam\in\R^m$, $\blam\ge\bzero$, $\nu>0$ and $\bG\in\Tsp^\perp$ with $\|\bG\|_2<1$ such that
\begin{equation}
  \bW_0 = \Lc^*(\blam)+\nu\,(\bu\bu^\Tg+\bG),
  \label{eq:cert}
\end{equation}
then $\bW_\star$ is the unique solution of~\eqref{eq:P}.
\end{theorem}

\begin{theorem}\label{thm:inexact}
Assume
\begin{enumerate}
  \item[(A1)] restricted injectivity, $\alpha>0$;
  \item[(A2)] there are $\blam\in\R^m$ with $\blam\ge\lambda_{\min}\boldsymbol1$, $\lambda_{\min}>0$, and $\nu>0$ such that $\bY=\bW_0-\Lc^*(\blam)-\nu\bu\bu^\Tg$ satisfies
  \begin{equation}
    \|P_{\Tsp'}(\bY)\|_F<\alpha\lambda_{\min},\qquad \|P_{\Tsp^\perp}(\bY)\|_2+\gamma\lambda_{\min}<\nu ;
  \end{equation}
  \item[(A3)] alignment, $P_\Kg(\bY)=\bzero$.
\end{enumerate}
Then $\bW_\star$ is the unique solution of~\eqref{eq:P}.
\end{theorem}

\begin{IEEEproof}[Proofs]
See Appendix~\ref{app:convex}.
\end{IEEEproof}

Theorem~\ref{thm:exact} needs no injectivity: the anchor certifies $\bW_\star$ when it is a nonnegative combination of measurement directions plus a strict subgradient of the nuclear norm at $\bW_\star$. The exact anchor satisfies~\eqref{eq:cert} with $\blam=\bzero$, $\nu=\rho$, $\bG=\bzero$. Conversely, if $\bW_\star$ solves~\eqref{eq:P}, $\bb>\bzero$ on the window of Section~\ref{sec:model} and $\nu>0$, the Karush--Kuhn--Tucker multipliers satisfy~\eqref{eq:cert} with $\|\bG\|_2\le1$.

Theorem~\ref{thm:inexact} is the robust version. (A1), implied by (A2), is a restricted $\ell_1$ lower bound modulo the continuous ambiguities, (A2) an approximate certificate, and (A3) asks the anchor to carry no first-order phase or shift misalignment. If $\Kg$ is spanned by the tangents of T1 and T2, which are orthogonal to $\bW_\star$ (Appendix~\ref{app:convex}), (A3) reduces to $P_\Kg(\bW_0)=\bzero$, the first-order optimality condition for $\bW_\star$ as the lift closest to $\bW_0$, so it holds by that choice. These are the conditions of~\cite[Thm.~2]{pinilla2025wavemax}, with the nuclear norm in place of the positive semidefinite constraint and the kernel $\Kg$ removed. Section~\ref{sec:exp} evaluates (A1) and checks the certificate by solving~\eqref{eq:P} exactly.

\section{The \frogx{} Algorithm}\label{sec:alg}

Program~\eqref{eq:P} needs the band, the norm and an anchor. \frogx{} (Algorithm~\ref{alg:frogx}) estimates them, computes the anchor by an initialization in the lift, refines it by convex surrogate steps, and removes the bias of the convex stage by a local polish.

\begin{algorithm}[t]
\caption{\frogx: estimate $\bx_{\rm out}$ from the trace $\bZ$ on $\Dset_L$}\label{alg:frogx}
\begin{algorithmic}[1]
\Require $\bZ$ on $\Dset_L$; $B=N/2$; $\beta=0.9$
\State $\bb\gets\sqrt{\bZ}$; $\Wset\gets$ band of Section~\ref{sec:model}; $\rho\gets$ norm estimate
\State $\bW\gets\bc_{\rm s}\bc_{\rm s}^\Tg$, $\bc_{\rm s}\in\C^B$ random, $\|\bc_{\rm s}\|_2^2=\rho$
\Statex \textit{Initialization}
\For{$500$ steps}
  \State $\bW_M\gets P_M(\bW)$ \Comment{fit magnitudes, keep phases}
  \State $\bW\gets\tfrac{\beta}{2}\big(R_SR_M+\mathrm{Id}\big)(\bW)+(1-\beta)\bW_M$
\EndFor
\State $\bc_0\gets\lead(P_M(\bW))$, $\|\bc_0\|_2^2\gets\rho$; $\bW\gets\bc_0\bc_0^\Tg$ \Comment{anchor $\bW_0$}
\State $\boldsymbol{\xi}\gets\bzero$; $\mu\gets10^{-2}\|\sym(\Aq^*(\bb))\|_*$
\Statex \textit{Convex surrogate steps}
\For{$3$ rounds}
  \State $\bt\gets\bb-\boldsymbol\xi$
  \Repeat \Comment{proximal gradient, step $\omega^{(j)}$}
    \State $\bV\gets\bW-\omega^{(j)}\Aq^*\big(\Aq(\bW)-\bt\odot\sgn(\Aq(\bW))\big)$
    \State $\bU\bSigma\bU^\Tg\gets\sym(\bV)$ \Comment{Takagi factorization}
    \State $\bW\gets\bU\max(\bSigma-\omega^{(j)}\mu\bI,\bzero)\bU^\Tg$
  \Until{a stopping rule of Section~\ref{sec:surrogate} holds}
  \State $\boldsymbol{\xi}\gets\max(\bb-|\Aq(\bW)|,\bzero)$; $\mu\gets0.1\mu$
\EndFor
\State $\bx_{\rm L}\gets\bQ\,\lead(\bW)$ \Comment{lifted estimate}
\Statex \textit{Polish}
\State $\bx_{\rm out}\gets$ LM iterations on $\ell$ in~\eqref{eq:polish}, started at $\bx_{\rm L}$
\State \Return $\bx_{\rm out}$
\end{algorithmic}
\end{algorithm}

\subsection{Band, Norm and Initialization}\label{sec:init}

The band $\Wset$ is the maximum-energy window of Section~\ref{sec:model}, with $B=N/2$. The norm is replaced by the estimate $\rho=\big(\frac{1}{J}\sum_{\tau\in\Dset_L,k}\bZ[\tau,k]\big)^{1/2}$, exact for $L=1$ by Lemma~\ref{lem:lift}(iv), and for $L>1$ assuming that the measured delays carry the average energy.

The lifted pulse $\bW_\star$ lies both in the set of matrices with $|\Aq(\bW)|=\bb$ and in the set of rank-one symmetric matrices. The initialization seeks a common point using
\begin{align}
  P_M(\bW) &= \bW+\Aq^+\big(\bb\odot\sgn(\Aq(\bW))-\Aq(\bW)\big),\\
  P_S(\bW) &= \lead(\bW)\lead(\bW)^\Tg ,
\end{align}
where $\Aq^+$ is the minimum-norm pseudoinverse on $\Sym^B$, applied by ten conjugate-gradient (CG) steps from zero. $P_M$ gives the lifted samples the measured magnitudes and keeps their phases, and $P_S$ is the best rank-one symmetric approximation. The plain alternation $\bW\leftarrow P_SP_M(\bW)$, the lifted spectral step of~\cite{pinilla2019frog,pinilla2024iaae,pinilla2025wavemax}, can stagnate away from the pulse~\cite{luke2005raar}. \frogx{} uses instead the relaxed averaged alternating reflections (RAAR)~\cite{luke2005raar,bauschke2002}, with $R_M=2P_M-\mathrm{Id}$ and $R_S=2P_S-\mathrm{Id}$:
\begin{equation}
  \bW \leftarrow \tfrac{\beta}{2}\big(R_SR_M + \mathrm{Id}\big)(\bW) + (1-\beta)P_M(\bW).
  \label{eq:raar}
\end{equation}
It runs $500$ steps with $\beta=0.9$ from one random in-band start $\bc_{\rm s}\bc_{\rm s}^\Tg$, $\|\bc_{\rm s}\|_2^2=\rho$. ($\beta=0$ gives $\bW\leftarrow P_M(\bW)$, not the plain alternation.) The anchor is $\bW_0=\bc_0\bc_0^\Tg$, with $\bc_0=\lead(P_M(\bW))$ rescaled to $\|\bc_0\|_2^2=\rho$.

\begin{proposition}\label{prop:fixed}
\begin{enumerate}
  \item[(i)] For $\bW\in\Sym^B$ with a simple leading singular value, $P_S(\bW)$ is the unique best rank-one approximation of $\bW$ in Frobenius norm, and it is symmetric.
  \item[(ii)] When CG converges, $P_M(\bW)$ is the orthogonal projection of $\bW$ onto the affine set $\{\bV\in\Sym^B:\Aq(\bV)=\bb\odot\sgn(\Aq(\bW))\}$, whenever this set is nonempty.
  \item[(iii)] $\bW_\star$ is a fixed point of $P_M$, $P_S$, $R_M$, $R_S$ and of~\eqref{eq:raar} for every $\beta$, also with a finite number of CG steps.
  \item[(iv)] For $L=1$ without the band ($\bQ=\bI$), $P_M(\bW)=\bW+\frac1N\A^*\big(\bb\odot\sgn(\A(\bW))-\A(\bW)\big)$. Hence $P_SP_M$ is the back-projection $P_S\big(\frac1N\A^*(\bb\odot\sgn(\A(\bW)))\big)$. When $\frac1N\Aq^*\Aq\neq\mathrm{Id}$, the back-projection map $\bW\mapsto P_S\big(\frac1N\Aq^*(\bb\odot\sgn(\Aq(\bW)))\big)$ does not fix $\bW_\star$ in general.
\end{enumerate}
\end{proposition}

\begin{IEEEproof}
See Appendix~\ref{app:fixed}.
\end{IEEEproof}

By item (iii), the minimum-norm correction keeps the lifted pulse fixed for every decimation; RAAR keeps this fixed point and only changes the path of the iterate. By item (iv), back-projection moves the pulse for $L\ge3$ (Table~\ref{tab:injectivity}). PCGP~\cite{kane1999pcgp,kane2008pcgp} is the back-projection of item (iv) in the full space with one power step toward $\lead$ per iteration, and its fixed-point property rests on $\A^*\A=N\,\mathrm{Id}$, which holds only for the complete trace.

\begin{figure*}[t]
  \centering
  \includegraphics[width=\textwidth]{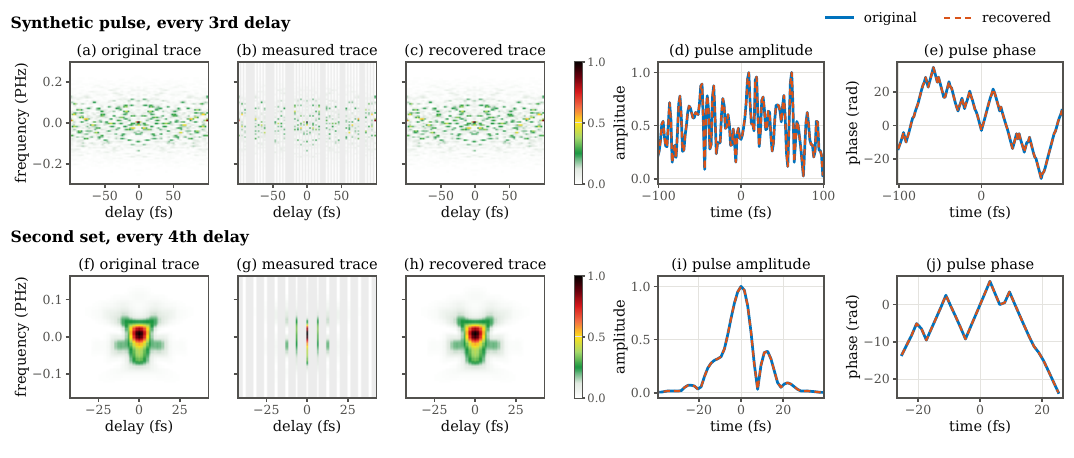}
  \caption{Recovery by \frogx{} of a synthetic pulse from every third delay ($67\%$ of the trace removed), top, and of a second-set pulse from every fourth delay ($75\%$ removed, with non-trivial sign patterns T5), bottom. (a)--(c) [(f)--(h)] are the original, measured (unmeasured delays in gray) and recovered traces, normalized to a unit peak. (d), (e) [(i), (j)] are the magnitude and phase of the recovered pulse (dashed) over the original (solid), aligned over $\T(\bx)$. Frequency is measured from the second-harmonic carrier.}
  \label{fig:example}
\end{figure*}

\begin{table*}[t]
\centering
\caption{Numerical analysis of the in-band lift ($N=128$, $B=64$, $\dim_\C\Sym^B=\InjDim$) for synthetic pulses 0, 5 and 10, as a function of the decimation $L$. Singular values of $\Lc$ on $\Tsp$ are normalized by $\sqrt N$; ranges are over the pulses. The last two columns give the relative error after one initialization step started at the true pulse.}
\label{tab:injectivity}
\setlength{\tabcolsep}{5pt}
\begin{tabular}{@{}rrrrcccc@{}}
\toprule
$L$ & $m$ & $\dim\ker\Aq$ & $\dim\Kg$ & smallest on $\Tsp'$ (bound on $\alpha$) & next on $\Tsp'$ & back-projection step & minimum-norm step \\
\midrule
\input{figures/tab_injectivity.tex} 
\bottomrule
\end{tabular}
\end{table*}

\subsection{Convex Surrogate Steps}\label{sec:surrogate}

For $N=128$, \eqref{eq:P} has $B(B+1)=4160$ real unknowns and up to $m=16384$ cones, costly for interior-point solvers in repeated use. \frogx{} instead runs proximal gradient steps, started at the anchor, on
\begin{equation}
  \underset{\bW\in\Sym^B}{\text{minimize}}\ \ \tfrac12\big\|\,|\Aq(\bW)|+\boldsymbol\xi-\bb\,\big\|_F^2+\mu\|\bW\|_* .
  \label{eq:pen}
\end{equation}
Unlike~\eqref{eq:P}, it drops the linear objective, so the anchor enters only as the starting point; it penalizes the nuclear norm, the convex surrogate of rank~\cite{recht2010}; and its fit is two-sided. The slack $\boldsymbol\xi=\max(\bb-|\Aq(\bW)|,\bzero)$, refreshed between rounds, keeps a sample below its bound at its starting value instead of pulling it up to $\bb$. The theorems of Section~\ref{sec:convex} therefore describe~\eqref{eq:P}, not this stage; Section~\ref{sec:exp} compares the two. The weight starts at $\mu=10^{-2}\|\sym(\Aq^*(\bb))\|_*$ and is divided by ten after each of three rounds, so the last round has a weight one hundred times smaller.

The amplitude term in~\eqref{eq:pen} is not convex, but with $\bt=\bb-\boldsymbol\xi\ge\bzero$ and $\bvphi^{(j)}=\sgn(\Aq(\bW^{(j)}))$ at the iterate $\bW^{(j)}$, the convex quadratic $F^{(j)}(\bW)=\tfrac12\|\Aq(\bW)-\bt\odot\bvphi^{(j)}\|_F^2$ majorizes it and touches it at $\bW^{(j)}$ with the same gradient if $\Aq(\bW^{(j)})$ has no zero where $\bt>\bzero$, since $|z-t\varphi|\ge||z|-t|$ for $|\varphi|=1$ or $t=0$. A proximal gradient step at $\bW^{(j)}$ is thus a step on $\min_{\bW\in\Sym^B}F^{(j)}(\bW)+\mu\|\bW\|_*$. With step size at most $1/\|\Aq\|^2$, it decreases~\eqref{eq:pen}, a majorization--minimization step. \frogx{} uses adaptive steps $\omega^{(j)}$ with non-monotone backtracking, which does not guarantee a decrease at every iteration. The proximal map is exact and stays in $\Sym^B$.

\begin{lemma}\label{lem:prox}
For $\bV\in\C^{B\times B}$ and $\theta>0$, the minimizer of $\frac12\|\bW-\bV\|_F^2+\theta\|\bW\|_*$ over $\bW\in\Sym^B$ is $\bU\max(\bSigma-\theta\bI,\bzero)\bU^\Tg$, where $\bU\bSigma\bU^\Tg$ is the Takagi factorization of $\sym(\bV)$.
\end{lemma}

\begin{IEEEproof}
See Appendix~\ref{app:fixed}.
\end{IEEEproof}

Each round runs at most $300$ iterations and stops when the residual $\|\bW^{(j+1)}-\bW^{(j)}\|_F/\omega^{(j)}$ falls below $10^{-5}$ of its maximum, or its normalized form below $10^{-5}$. The lifted estimate is $\bx_{\rm L}=\bQ\lead(\bW)$. An anchor supplied as a pulse $\bq_0$ is first replaced by $M\bq_0$ when this keeps more of its energy in the band, as T4 allows.

\subsection{Polish and Complexity}\label{sec:polish}

The polish removes the remaining bias of the penalty by at most $150$ Levenberg--Marquardt (LM) iterations~\cite{marquardt1963} from $\bx_{\rm L}$ on
\begin{equation}
  \ell(\bq)=\tfrac12\sum_{\tau\in\Dset_L,k}\big(\bZ_{\bq}[\tau,k]-\bZ[\tau,k]\big)^2,\qquad \bq\in\C^N,
  \label{eq:polish}
\end{equation}
and returns the estimate $\bx_{\rm out}$. It is local and runs in $\C^N$ without the band, so for decimations with T5 patterns it can reach a pattern of the pulse outside the band (Section~\ref{sec:exp}).

$\Aq$ is applied matrix-free. Forming $\bQ\bW\bQ^\Tg$ costs $O(N^2B)$, and extracting the $J$ diagonals and their DFTs $O(N^2(J+\log N))$. A proximal gradient iteration costs two applications of $\Aq$, one $O(B^3)$ Takagi factorization and the line search. An initialization step costs one CG solve (about twenty applications of $\Aq$ or its adjoint) and one factorization.

\section{Numerical Experiments}\label{sec:exp}

\begin{figure}[t]
  \centering
  \includegraphics[width=\columnwidth]{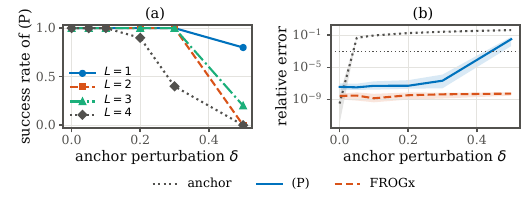}
  \caption{Exact solution of~\eqref{eq:P} for $N=\CvxN$ versus the perturbation $\delta$ of the anchor. (a) Success rate of~\eqref{eq:P} for the complete trace ($L=1$) and decimated traces. (b) Median relative error, with interquartile range, of the anchor, the solution of~\eqref{eq:P} and \frogx{}, over all $L$. The dotted line marks the success threshold $10^{-3}$.}
  \label{fig:convex}
\end{figure}

\begin{figure*}[t]
  \centering
  \includegraphics[width=\textwidth]{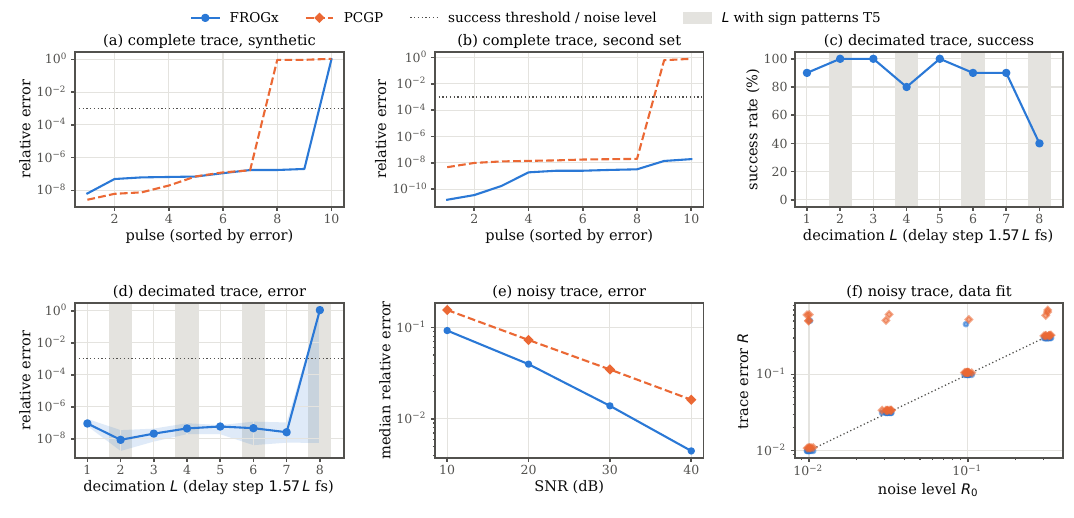}
  \caption{Recovery by \frogx{} and PCGP. (a), (b) Complete trace: relative errors sorted per method, for the synthetic set and the second set. (c), (d) Decimated traces (every $L$-th delay, synthetic pulses): success rate and median error, with interquartile range; shaded columns mark the $L$ with non-trivial sign patterns T5. (e) Noisy complete traces: median relative error versus SNR. (f) Trace error $R$ of each noisy run versus the noise level $R_0$. The dotted line marks the success threshold $10^{-3}$ in (a), (b), (d), and the noise level in (f), where points on it fit the data to the noise level.}
  \label{fig:results}
\end{figure*}

This section tests \frogx{} on complete, decimated and noisy traces. It also solves~\eqref{eq:P} exactly on small pulses, to check the guarantees of Section~\ref{sec:lift}.

\emph{Setup:} Following~\cite{pinilla2019frog}, the synthetic set has 100 unit-norm pulses with $N=128$, each the inverse DFT of a Gaussian amplitude (standard deviation $B/4$ bins) on the $B=N/2$ centered bins with random spectral phase, hence exactly band-limited, with rms time--bandwidth products \TBPSynMin--\TBPSynMax\ (median \TBPSynMed). A second set has 100 unit-norm pulses with smoother spectral phase, products \TBPSetMin--\TBPSetMax\ (median \TBPSetMed), and all but $1.1\times10^{-7}$ of the energy in $N/2$ bins. Both sets use the time grid of the second set, with step $\Delta t=1.57$~fs over $[-100,100]$~fs. Delays are thus multiples of $\Delta t$, every $L$-th delay is a delay step of $L\Delta t$, and the frequency step is $1/(N\Delta t)=4.96$~THz. Errors are the relative distance of Definition~\ref{def:dist}. The trace error is $R=\|\bZ_{\bx_{\rm out}}-\tilde\bZ\|_F/\|\tilde\bZ\|_F$ for the measured trace $\tilde\bZ$, as in~\cite{geib2019copra} without the scale factor, which the norm estimate fixes. For a trace with additive noise $\be$, the noise level is $R_0=\|\be\|_2/\|\bZ\|_F$~\cite{geib2019copra}. The true pulse has $R\approx R_0$, so an estimate with $R\approx R_0$ fits the data as well as the pulse. PCGP needs the complete trace. It runs up to $5000$ iterations from a Gaussian pulse with random phase, stops at trace error $10^{-12}$, and returns the iterate of smallest trace error. \frogx{} uses one random start per pulse and the parameters of Section~\ref{sec:alg}, with a single seed and one CPU thread.

\emph{Example:} In Fig.~\ref{fig:example}, the trace of $\bx_{\rm out}$ matches that of the pulse at every delay, including the unmeasured ones. The estimate $\bx_{\rm out}$ overlaps the aligned pulse, with error \ExErr\ for the synthetic pulse and \ExBErr\ for the second-set pulse.

\emph{In-band lift and restricted injectivity:} By Table~\ref{tab:injectivity} ($N=128$, $B=64$), the lift is injective for $L\le3$ and has a null space for every $L\ge4$, also for $L=5$ and $L=7$, coprime to $N$. For every $L$ and tested pulse, $\Kg$ has dimension two (global phase and shift). The smallest singular value of $\Lc$ on $\Tsp'$, a lower bound for $\alpha$ since $\|\cdot\|_1\ge\|\cdot\|_2$, ranges from $0.14\sqrt N$ to $0.50\sqrt N$, so (A1) holds even where $\Aq$ has a large null space. The last two columns illustrate Proposition~\ref{prop:fixed}(iv): one back-projection step from the true pulse moves it by $0.29$ at $L=2$ (a pure scaling by $1/\sqrt2$, since there $\Aq^*\Aq=\frac N2\mathrm{Id}$) and by up to $0.74$ at $L=8$, while the minimum-norm correction keeps it fixed to $10^{-9}$.

\emph{Exact solution of~\eqref{eq:P}:} We solve~\eqref{eq:P} with Clarabel through CVXPY for $N=\CvxN$, $B=N/2$ (\CvxPulses\ synthetic pulses, $L=1,2,3,4$), with anchors $\bc_0=\bc+\delta\|\bc\|_2\boldsymbol e/\|\boldsymbol e\|_2$, $\boldsymbol e$ complex Gaussian, rescaled to $\|\bc\|_2$, for $\delta$ from $0$ to \CvxDeltaMax. By Fig.~\ref{fig:convex}(a), the solution is the pulse, with rank one and median error \CvxMedianP, in \CvxSuccessSmall\ of the instances with $\delta\le0.2$, for complete and decimated traces alike. The solver stops at moderate accuracy, so its multipliers give approximate certificates of Theorem~\ref{thm:exact}: in all \CvxSuccessCount\ recovered instances, $\blam>\bzero$, $\bG=(\bW_0-\Lc^*(\blam))/\nu-\bu\bu^\Tg$ lies in $\Tsp^\perp$ up to a relative residual of \CvxTangent, and $\|P_{\Tsp^\perp}(\bG)\|_2$ ranges from \CvxGmin\ to \CvxGmax, the top within the residuals of one. In the \CvxFailCount\ failures, $\|P_{\Tsp^\perp}(\bG)\|_2\ge\CvxFailGmin>1$. By Fig.~\ref{fig:convex}(b), \frogx{} started at the same anchors reaches a median error of \CvxMedianFROGx\ ($\delta\le0.2$). It succeeds in \CvxFROGxSuccess\ of the instances, also at $\delta=\CvxDeltaMax$, where~\eqref{eq:P} often fails. \frogx{} uses the anchor only as a starting point, whereas the linear objective of~\eqref{eq:P} ties the solution to it.

\emph{Complete trace:} On the synthetic set (Fig.~\ref{fig:results}(a), \BenchSynTrials\ pulses), \frogx{} succeeds on \BenchSynFROGxSuccess\ with median error \BenchSynFROGxMedian, and PCGP on \BenchSynPCGPSuccess\ (median \BenchSynPCGPMedian). On the second set (Fig.~\ref{fig:results}(b), \BenchSetTrials\ pulses), they succeed on \BenchSetFROGxSuccess\ and \BenchSetPCGPSuccess. The data verify a recovery: the final misfit is \BenchSynGoodMisfit\ for successes and \BenchSynFailMisfit\ for failures, which are stalls of the single random start. On one thread, \frogx{} takes a median of \BenchSynTime~s per pulse, and PCGP \BenchSynPCGPTime~s.

\begin{table}[t]
\centering
\caption{Decimated traces: median error and success rate of \frogx, and number of failures that fit the measured trace to $10^{-8}$. T5 marks the $L$ with non-trivial sign patterns}
\label{tab:incomplete}
\setlength{\tabcolsep}{5pt}
\begin{tabular}{@{}rrcccr@{}}
\toprule
$L$ & $m$ & T5 & median error & success & fits \\
\midrule
\input{figures/tab_incomplete_short.tex} 
\bottomrule
\end{tabular}
\end{table}

\emph{Decimated traces:} With every $L$-th delay, $L=1,\dots,8$ (Fig.~\ref{fig:results}(c), (d), Table~\ref{tab:incomplete}, \IncTrials\ pulses per $L$), \frogx{} succeeds on \IncSuccessOne, \IncSuccessTwo, \IncSuccessThree, \IncSuccessFour, \IncSuccessFive, \IncSuccessSix, \IncSuccessSeven\ and \IncSuccessEight\ of the pulses. PCGP does not apply. $L=8$, with $16$ delays, is the hard case. Its failures marked as exact fits reproduce the measured trace to $10^{-14}$ with errors of order one. Each of these estimates leaks 8--10\% of its energy out of the band and is a T5 pattern with $\chi=-1$: its relative distance to $\bs\odot S_a\bx$, for some $\bs$ and $a$, is below $10^{-10}$. These failures are thus trivial ambiguities of the decimated trace outside the band. Verifying a recovery from the data therefore requires both a small misfit and a small out-of-band energy, which our experiments record.

\emph{Noisy traces:} We add white Gaussian noise $\be$ to the complete trace with $\text{SNR}=10\log_{10}(\|\bZ\|_F^2/\|\be\|_2^2)$~\cite{pinilla2019frog}, so $R_0=10^{-\text{SNR}/20}$. The algorithm is unchanged. By Fig.~\ref{fig:results}(e) (\NoiseTrials\ runs per SNR), \frogx{} attains median errors \NoiseTenFROGx, \NoiseTwentyFROGx, \NoiseThirtyFROGx\ and \NoiseFortyFROGx\ at 10, 20, 30 and 40~dB, against \NoiseTenPCGP, \NoiseTwentyPCGP, \NoiseThirtyPCGP\ and \NoiseFortyPCGP\ for PCGP. Fig.~\ref{fig:results}(f) plots, as in~\cite{geib2019copra}, the trace error of each run against the noise level. Runs on the dotted line fit the data to the noise level.

\section{Conclusion}

This paper placed second-harmonic FROG retrieval in a convex framework. Besides the classical ambiguities, the trace has a half-band modulation, the self-gated case of a blind-FROG ambiguity. When decimated, it also has sign patterns. The distance to all of them measures success in the signal domain. A complex symmetric lift restricted to the band turns recovery into a convex program over a nuclear-norm ball. Dual certificates guarantee exact recovery for this complex symmetric lift, which is not positive semidefinite. Solved exactly on small pulses, the program returns the pulse from perturbed anchors, and the solver's multipliers form approximate certificates. \frogx{} pairs a penalized form of this program with a lifted initialization and a local polish. It recovered band-limited pulses from complete, decimated and noisy traces, and succeeded more often than PCGP on complete traces. With $N/8$ delays, some of its failures reproduce the data exactly. They are sign patterns of the pulse outside the band, so the band limit is part of the measurement model, not only of the algorithm. Future work includes solving other FROG geometries, blind and cross-correlation FROG with rectangular low-rank lifts, and certificates built from the data.

\appendices

\section{Proof of Proposition~\ref{prop:ambiguities}}\label{app:ambiguities}

Let $\by$ be $M\bx$ or $\bs\odot\bx$, and let $\bg'_\tau=\by\odot\bPhi_\tau\by$ be its gated signal. The trace of $\by$ is $|\hat\bg'_\tau[k]|^2$. It therefore suffices to show that $\hat\bg'_\tau$ equals $\hat\bg_\tau$ up to a factor of unit modulus at every measured delay.
\begin{itemize}
  \item \emph{T4, half-band modulation.} For $\by=M\bx$, $\bg'_\tau[n]=(-1)^n(-1)^{n+\tau}\bg_\tau[n]=(-1)^\tau\bg_\tau[n]$. The sign $(-1)^n$ is well defined modulo $N$ because $N$ is even. Hence $\hat\bg'_\tau=(-1)^\tau\hat\bg_\tau$ for every delay $\tau$.

  \item \emph{T5, sign patterns.} For $\by=\bs\odot\bx$, iterating $\bs[n+L]=\chi\,\bs[n]$ gives $\bs[n+pL]=\chi^p\bs[n]$. The orbit $n,n+L,n+2L,\dots$ returns to $n$ after $N/g$ steps, so $\chi^{N/g}=1$ is needed for such $\bs$ to exist. Since $\bs[n]^2=1$,
  \begin{equation*}
    \bg'_{pL}[n]=\bs[n]\,\bs[n+pL]\,\bx[n]\,\bx[n+pL]=\chi^p\,\bg_{pL}[n].
  \end{equation*}
  Hence $\hat\bg'_{pL}=\chi^p\hat\bg_{pL}$ at every measured delay $pL$. The relation holds only at multiples of $L$, so these patterns are ambiguities of the decimated trace only. \hfill$\blacksquare$
\end{itemize}

\section{Proof of Theorem~\ref{thm:metric}}\label{app:metric}

We first collect properties of the maps $C$, $M$ and $S_a$ that define $\T(\bx)$ in~\eqref{eq:group}, and then prove each item.

\emph{The maps.} $C$, $M$ and $S_a$ map $\Bs$ to itself and preserve the norm. Indeed, $\widehat{C\bx}=\overline{\hat\bx}$ keeps the support of $\hat\bx$, $M$ moves it by $N/2$ bins, and $S_a$ keeps it. The map $S_a$ is defined through the representatives $\kappa$ of the band of each signal. Another choice multiplies $S_a\bx$ by a global phase, which T1 absorbs.
The maps satisfy the following relations:
\begin{itemize}
  \item[(a)] $Ce^{i\psi}=e^{-i\psi}C$;
  \item[(b)] $CS_a=S_{-a}C$, since the conjugation in $C$ reverses the phase $e^{-2\pi i\kappa a/N}$ of $S_a$;
  \item[(c)] $CM=MC$, since $\overline{(-1)^{-n}\bx[-n]}=(-1)^n\overline{\bx[-n]}$;
  \item[(d)] $S_aM=e^{-i\pi a}MS_a$, with the representatives $\kappa+N/2$ for the band of $M\bx$;
  \item[(e)] $Me^{i\psi}=e^{i\psi}M$, $S_aS_{a'}=S_{a+a'}$ and $C^2=M^2=\mathrm{Id}$.
\end{itemize}
By (a)--(e), a composition of maps of the form in~\eqref{eq:group} is again of that form, and so is the inverse of one. Hence $\T(\bz)\subseteq\T(\bx)$ for every $\bz\in\T(\bx)$.

\emph{(i)} The map $(\psi,a,\varepsilon,h)\mapsto e^{i\psi}S_aC^\varepsilon M^h\bx$ is continuous on the compact set $[0,2\pi]\times[0,N]\times\{0,1\}^2$. Its image is $\T(\bx)$, since $S_{a+N}=S_a$ ($\kappa(k)$ is an integer). Hence $\T(\bx)$ is compact, and the continuous function $\bz\mapsto\|\bq-\bz\|_2$ attains its minimum on it. For the Lipschitz bound, let $\bz'$ attain $\dist(\bx,\bq')$. Then $\dist(\bx,\bq)\le\|\bq-\bz'\|_2\le\|\bq-\bq'\|_2+\dist(\bx,\bq')$. Exchanging $\bq$ and $\bq'$ gives the bound.

\emph{(ii)} By the closure under composition and inverses, $\T(\bz)\subseteq\T(\bx)$ and $\bx\in\T(\bz)$. Hence $\T(\bz)=\T(\bx)$, and the two distances are minima over the same set.

\emph{(iii)} Fix $(a,\varepsilon,h)$ and let $\bz_0=\bz_{a,\varepsilon,h}$, so that $\|\bz_0\|_2=\|\bx\|_2$. Then
\begin{equation*}
  \|\bq-e^{i\psi}\bz_0\|_2^2=\|\bq\|_2^2+\|\bx\|_2^2-2\re\big(e^{-i\psi}\bz_0^H\bq\big).
\end{equation*}
It is minimized at $\psi=\arg(\bz_0^H\bq)$, with value $\|\bq\|_2^2+\|\bx\|_2^2-2|\bz_0^H\bq|$. By (c) and (d), $\bz_0$ equals $S_aC^\varepsilon M^h\bx$ up to a global phase. So~\eqref{eq:dist-closed} minimizes over all of $\T(\bx)$. To compute $f_{\varepsilon,h}$, let $\by=C^\varepsilon\bx$. Since $M$ is real, diagonal and symmetric, $\bz_0^H\bq=(S_a\by)^H M^h\bq$. By Parseval,
\begin{equation*}
  (S_a\by)^H M^h\bq=\frac1N\sum_k e^{2\pi i\kappa(k)a/N}\,\overline{\hat\by[k]}\,\widehat{M^h\bq}[k],
\end{equation*}
a trigonometric polynomial in $a$. At integer $a$, it is the cyclic cross-correlation $\sum_n\overline{\by[n-a]}\,(M^h\bq)[n]$. \hfill$\blacksquare$

\section{Proof of Lemma~\ref{lem:lift}}\label{app:lift}

We prove the items of Lemma~\ref{lem:lift} in turn. Recall that $\bB_{\tau,k}=\bPhi_\tau^\Tg\diag(e^{-2\pi i nk/N})_n$, where $\bPhi_\tau[n,n']=1$ if $n'=n+\tau$ and $0$ otherwise.

\emph{(i)} By the cyclic property of the trace, and since $(\bX\bPhi_\tau^\Tg)[n,n]=\sum_{n'}\bX[n,n']\bPhi_\tau[n,n']$,
\begin{align*}
  \tr(\bB_{\tau,k}\bX)&=\sum_n e^{-2\pi i nk/N}\,(\bX\bPhi_\tau^\Tg)[n,n]\\
  &=\sum_n e^{-2\pi i nk/N}\,\bX[n,n+\tau]=\hat d_\tau(\bX)[k].
\end{align*}
At $\bX=\bx\bx^\Tg$, the diagonal is $d_\tau(\bx\bx^\Tg)=\bx\odot\bPhi_\tau\bx=\bg_\tau$, which proves~\eqref{eq:lifted}.

\emph{(ii)} $\bPhi_\tau$ is a permutation, and the diagonal matrix has unit-modulus entries. Hence $\bB_{\tau,k}$ is unitary and $\|\bB_{\tau,k}\|_2=1$. The bound follows from $|\tr(\bB\bX)|\le\|\bB\|_2\|\bX\|_*$, which holds for any $\bB$.

\emph{(iii)} By (i) and Parseval over $k$,
\begin{equation*}
  \|\A(\bX)\|_F^2=\sum_{\tau\in\Dset_L}\sum_k|\hat d_\tau(\bX)[k]|^2=N\sum_{\tau\in\Dset_L}\|d_\tau(\bX)\|_2^2 .
\end{equation*}
The $N$ cyclic diagonals partition the entries of $\bX$, so the sum over all $\tau\in\Z_N$ is $\|\bX\|_F^2$. The sum over $\Dset_L$ is therefore at most $N\|\bX\|_F^2$, with equality for $L=1$. For $L=1$, the identity $\|\A(\bX)\|_F^2=N\|\bX\|_F^2$ holds for all $\bX\in\Sym^N$. By polarization, it is equivalent to $\A^*\A=N\,\mathrm{Id}$ on $\Sym^N$.

\emph{(iv)} Take $L=1$ and $\bX=\bx\bx^\Tg$ in (iii). Then $\sum_{\tau,k}\bZ[\tau,k]=\|\A(\bx\bx^\Tg)\|_F^2=N\|\bx\bx^\Tg\|_F^2=N\|\bx\|_2^4$.

\emph{(v)} The matrix $\bx\bx^\Tg$ has rank one, with the single singular value $\|\bx\|_2^2$. Hence $\|\bx\bx^\Tg\|_*=\|\bx\|_2^2$. If $\bx\bx^\Tg=\bq\bq^\Tg\neq\bzero$, the two matrices have the same range, so $\bq=\zeta\bx$ for some $\zeta\in\C$. Then $\zeta^2\bx\bx^\Tg=\bx\bx^\Tg$ gives $\zeta^2=1$, that is, $\bq=\pm\bx$. \hfill$\blacksquare$

\section{Proofs of Theorems~\ref{thm:exact} and~\ref{thm:inexact}}\label{app:convex}

We first describe the tangent space $\Tsp$ and prove two facts on the nuclear norm. We then prove the two theorems. Finally, we show that the tangents of T1 and T2 lie in $\Kg$ and are orthogonal to $\bW_\star$.

\emph{Tangent space.} Let $\bv=\overline{\bu}$. Then $\bu\bu^\Tg=\bu\bv^H$, so $\bW_\star=\rho\,\bu\bv^H$ is a singular value decomposition. The tangent space of the rank-one matrices at $\bW_\star$ in $\C^{B\times B}$ is
\begin{equation*}
  \{\bu\boldsymbol w^H+\boldsymbol r\bv^H\}=\{\bu\boldsymbol w'^\Tg+\boldsymbol r\bu^\Tg\},\qquad \boldsymbol w'=\overline{\boldsymbol w}.
\end{equation*}
Such a matrix is symmetric if and only if $\bu(\boldsymbol w'-\boldsymbol r)^\Tg$ is symmetric, that is, $\boldsymbol w'=\boldsymbol r+\zeta\bu$ for some $\zeta\in\C$. With $\bh=(\boldsymbol r+\zeta\bu/2)/\sqrt\rho$, the matrix is then $\bc\bh^\Tg+\bh\bc^\Tg$. The symmetric elements of the tangent space are therefore exactly $\Tsp$. The projection onto the complement of the tangent space is $\bH\mapsto(\bI-\bu\bu^H)\bH(\bI-\bv\bv^H)$. Since $\bI-\bv\bv^H=\bPi^\Tg$, it equals $\bH\mapsto\bPi\bH\bPi^\Tg$. This map sends $\Sym^B$ to itself. Hence $\Sym^B=\Tsp\oplus\Tsp^\perp$ orthogonally, with $\Tsp^\perp=\{\bPi\bH\bPi^\Tg:\bH\in\Sym^B\}$.

\emph{(N1) Lower bound.} For every $\bW\in\C^{B\times B}$,
\begin{equation*}
  \|\bW\|_*\ge\inner{\bu\bv^H}{\bW}+\|P_{\Tsp^\perp}(\bW)\|_* .
\end{equation*}
To see this, let $\bG'$ be the polar factor of $P_{\Tsp^\perp}(\bW)$. Then $\|\bG'\|_2\le1$ and $\inner{\bG'}{P_{\Tsp^\perp}(\bW)}=\|P_{\Tsp^\perp}(\bW)\|_*$. The column space of $\bG'$ is orthogonal to $\bu$, and its row space to $\bv$. Hence $\inner{\bG'}{\bW}=\inner{\bG'}{P_{\Tsp^\perp}(\bW)}$ and $\|\bu\bv^H+\bG'\|_2=1$. By duality of the nuclear and spectral norms, $\|\bW\|_*\ge\inner{\bu\bv^H+\bG'}{\bW}$, which is the bound.

\emph{(N2) Equality case.} If $\|\bW\|_*\le\rho$ and $\inner{\bu\bv^H}{\bW}=\rho$, then $\bW=\bW_\star$. Indeed,
\begin{equation*}
  \rho\ge\|\bW\|_*\ge\sigma_1(\bW)\ge|\bu^H\bW\bv|\ge\re(\bu^H\bW\bv)=\rho,
\end{equation*}
so equality holds throughout. The first equality shows that $\bW$ has rank one, with $\sigma_1(\bW)=\rho$. The second shows that $\bu$ and $\bv$ are its singular vectors, up to phases. The last shows that $\bu^H\bW\bv=\rho$ is real. Hence $\bW=\rho\,\bu\bv^H=\bW_\star$.

\emph{Proof of Theorem~\ref{thm:exact}.} Let $\bW$ be feasible. Feasibility gives $\Lc(\bW)\le\bb=\Lc(\bW_\star)$, so $\blam^\Tg\Lc(\bW)\le\blam^\Tg\bb$ since $\blam\ge\bzero$. Since $\bG\in\Tsp^\perp$, $\inner{\bG}{\bW}=\inner{\bG}{P_{\Tsp^\perp}(\bW)}$. By~\eqref{eq:cert},
\begin{align*}
  \inner{\bW_0}{\bW}&=\blam^\Tg\Lc(\bW)+\nu\inner{\bu\bv^H}{\bW}+\nu\inner{\bG}{P_{\Tsp^\perp}(\bW)}\\
  &\le\blam^\Tg\bb+\nu\big(\inner{\bu\bv^H}{\bW}+\|\bG\|_2\|P_{\Tsp^\perp}(\bW)\|_*\big).
\end{align*}
By (N1) and $\|\bW\|_*\le\rho$, the term in parentheses satisfies
\begin{multline*}
  \inner{\bu\bv^H}{\bW}+\|\bG\|_2\|P_{\Tsp^\perp}(\bW)\|_*\\
  \le\|\bW\|_*-(1-\|\bG\|_2)\|P_{\Tsp^\perp}(\bW)\|_*\le\rho .
\end{multline*}
Moreover, $\inner{\bG}{\bW_\star}=0$ and $\inner{\bu\bv^H}{\bW_\star}=\rho$, so $\inner{\bW_0}{\bW_\star}=\blam^\Tg\bb+\nu\rho$. Hence $\inner{\bW_0}{\bW}\le\inner{\bW_0}{\bW_\star}$, and $\bW_\star$ is a solution. Now let $\bW$ be another solution. Then all the inequalities above are equalities. Since $\|\bG\|_2<1$, this gives $P_{\Tsp^\perp}(\bW)=\bzero$ and then $\inner{\bu\bv^H}{\bW}=\rho$. By (N2), $\bW=\bW_\star$. \hfill$\blacksquare$

\emph{Proof of Theorem~\ref{thm:inexact}.} The point $\bW_\star$ is feasible. Let $\bW\neq\bW_\star$ be feasible, and let $\bH=\bW-\bW_\star$. Since $\Sym^B=\Tsp'\oplus\Kg\oplus\Tsp^\perp$ orthogonally, we write $\bH=\bH_{\Tsp'}+\bH_\Kg+\bH_{\Tsp^\perp}$. We show that $\inner{\bW_0}{\bH}<0$.

Two facts follow from feasibility. First, $\Lc(\bH)=\Lc(\bW)-\bb\le\bzero$. Second, $P_{\Tsp^\perp}(\bW)=\bH_{\Tsp^\perp}$, and (N1) with $\|\bW\|_*\le\rho$ gives
\begin{equation*}
  \inner{\bu\bv^H}{\bH}\le-\|\bH_{\Tsp^\perp}\|_* .
\end{equation*}
By the definition of $\bY$ in (A2),
\begin{equation*}
  \inner{\bW_0}{\bH}=\blam^\Tg\Lc(\bH)+\nu\inner{\bu\bv^H}{\bH}+\inner{\bY}{\bH}.
\end{equation*}
We bound the three terms. For the first, $\Lc(\bH)\le\bzero$ and $\blam\ge\lambda_{\min}\boldsymbol1$. Since $\Lc(\bH_\Kg)=\bzero$, the definitions of $\alpha$ and $\gamma$ give
\begin{align*}
  \blam^\Tg\Lc(\bH)&\le-\lambda_{\min}\|\Lc(\bH)\|_1\\
  &\le-\lambda_{\min}\big(\alpha\|\bH_{\Tsp'}\|_F-\gamma\|\bH_{\Tsp^\perp}\|_*\big).
\end{align*}
The second term is at most $-\nu\|\bH_{\Tsp^\perp}\|_*$. For the third, (A3) removes the component in $\Kg$, so
\begin{align*}
  \inner{\bY}{\bH}&=\inner{P_{\Tsp'}(\bY)}{\bH_{\Tsp'}}+\inner{P_{\Tsp^\perp}(\bY)}{\bH_{\Tsp^\perp}}\\
  &\le\|P_{\Tsp'}(\bY)\|_F\|\bH_{\Tsp'}\|_F+\|P_{\Tsp^\perp}(\bY)\|_2\|\bH_{\Tsp^\perp}\|_* .
\end{align*}
Altogether,
\begin{multline*}
  \inner{\bW_0}{\bH}\le-\big(\alpha\lambda_{\min}-\|P_{\Tsp'}(\bY)\|_F\big)\|\bH_{\Tsp'}\|_F\\
  -\big(\nu-\gamma\lambda_{\min}-\|P_{\Tsp^\perp}(\bY)\|_2\big)\|\bH_{\Tsp^\perp}\|_* .
\end{multline*}
Both coefficients are positive by (A2). Hence $\inner{\bW_0}{\bH}<0$ unless $\bH_{\Tsp'}=\bH_{\Tsp^\perp}=\bzero$, that is, unless $\bH\in\Kg$. In that case, $\Lc(\bH)=\bzero$ and $\inner{\bY}{\bH}=0$, so $\inner{\bW_0}{\bH}=\nu\inner{\bu\bv^H}{\bH}\le0$. Equality would give $\inner{\bu\bv^H}{\bW}=\rho$, and then $\bW=\bW_\star$ by (N2), a contradiction. Hence $\inner{\bW_0}{\bH}<0$ for every feasible $\bW\neq\bW_\star$. \hfill$\blacksquare$

\emph{The kernel $\Kg$.} We show that the tangents of T1 and T2 at $\bW_\star$ lie in $\Kg$ and are orthogonal to $\bW_\star$.
\begin{itemize}
  \item \emph{T1, global phase.} The lift of $e^{i\psi}\bc$ is $e^{2i\psi}\bW_\star$, with tangent direction $i\bW_\star=\bc\bh^\Tg+\bh\bc^\Tg$ for $\bh=i\bc/2$. It lies in $\ker\Lc$, since $\Lc(i\bW_\star)=\re(\overline\bvphi\odot i\bb\odot\bvphi)=\re(i\bb\odot|\bvphi|^2)=\bzero$. It is orthogonal to $\bW_\star$, since $\inner{\bW_\star}{i\bW_\star}=\re(i\|\bW_\star\|_F^2)=0$.

  \item \emph{T2, continuous shift.} Let $k_j=k_0+j$ be the bins of the band. The shift $S_a$ maps $\bc$ to $\bc_a=\bD_a\bc$, with $\bD_a=\diag(e^{-2\pi i\kappa(k_j)a/N})_j$. By T2, $|\Aq(\bc_a\bc_a^\Tg)|=\bb$ for every $a$. Let $\boldsymbol\Delta=\diag(\kappa(k_j))_j$ and $\bc'=-\frac{2\pi i}{N}\boldsymbol\Delta\bc$, the derivative of $\bc_a$ at $a=0$. Where $\bb[\tau,k]>0$, differentiating $|\Aq(\bc_a\bc_a^\Tg)|$ at $a=0$ gives the entry of $\Lc(\bc'\bc^\Tg+\bc\bc'^\Tg)$, which is therefore zero. Where $\bb[\tau,k]=0$, $\bvphi[\tau,k]=0$, and the entry is zero as well. Hence $\bc'\bc^\Tg+\bc\bc'^\Tg\in\Tsp\cap\ker\Lc=\Kg$. Moreover,
  \begin{equation*}
    \inner{\bW_\star}{\bc'\bc^\Tg+\bc\bc'^\Tg}=2\|\bc\|_2^2\,\re(\bc^H\bc').
  \end{equation*}
  Since $\boldsymbol\Delta$ is real, $\bc^H\bc'=-\frac{2\pi i}{N}\bc^H\boldsymbol\Delta\bc$ is imaginary, and the inner product vanishes.
\end{itemize}
Every $\bH\in\Kg$ satisfies $\Lc(\bH)=\bzero$, so $\inner{\Lc^*(\blam)}{\bH}=\blam^\Tg\Lc(\bH)=0$. Suppose that $\Kg$ is spanned by these two tangents. Then $\Kg$ is also orthogonal to $\bu\bv^H=\bW_\star/\rho$, and $P_\Kg(\bY)=P_\Kg(\bW_0)$. This is the reduction of (A3) used in Section~\ref{sec:convex}. Section~\ref{sec:exp} checks numerically that the two tangents span $\Kg$.

\section{Proofs of Proposition~\ref{prop:fixed} and Lemma~\ref{lem:prox}}\label{app:fixed}

The adjoint of a map on $\Sym^B$ is taken with the real inner product $\inner{\cdot}{\cdot}$, so it includes the symmetrization $\sym$.

\emph{Proposition~\ref{prop:fixed}(i).} Let $\bW=\bU\bSigma\bU^\Tg$ be a Takagi factorization. Since $\bU^\Tg=(\overline\bU)^H$, it is also a singular value decomposition, with left singular vectors $\bU$ and right singular vectors $\overline\bU$. By the Eckart--Young theorem~\cite{eckart1936}, the best rank-one approximation of $\bW$ is
\begin{equation*}
  \sigma_1\bu_1\overline{\bu_1}^H=\sigma_1\bu_1\bu_1^\Tg=\lead(\bW)\lead(\bW)^\Tg .
\end{equation*}
It is unique when $\sigma_1>\sigma_2$, and it is symmetric.

\emph{Proposition~\ref{prop:fixed}(ii).} Let $\boldsymbol r=\bb\odot\sgn(\Aq(\bW))-\Aq(\bW)$. The affine set of item (ii) is $\{\bV\in\Sym^B:\Aq(\bV-\bW)=\boldsymbol r\}$. It is nonempty exactly when $\boldsymbol r$ lies in the range of $\Aq$. The projection of $\bW$ onto it is $\bW+\bH$, where $\bH$ is the minimum-norm solution of $\Aq(\bH)=\boldsymbol r$, that is, $\bH=\Aq^+(\boldsymbol r)$. CG solves the normal equations $\Aq^*\Aq(\bH)=\Aq^*(\boldsymbol r)$. Started at zero, its iterates stay in the range of $\Aq^*$, which is the orthogonal complement of $\ker\Aq$. Its limit therefore solves $\Aq(\bH)=\boldsymbol r$ and is orthogonal to $\ker\Aq$. This is the minimum-norm solution.

\emph{Proposition~\ref{prop:fixed}(iii).} Since $|\Aq(\bW_\star)|=\bb$, we have $\bb\odot\sgn(\Aq(\bW_\star))=\Aq(\bW_\star)$. This also holds at samples with $\bb[\tau,k]=0$, where both sides vanish. Hence $\boldsymbol r=\bzero$ at $\bW_\star$. CG started at zero then returns zero after any number of steps, and $P_M(\bW_\star)=\bW_\star$. Since $\bW_\star$ has rank one, its leading singular value is simple, and $P_S(\bW_\star)=\bW_\star$ by item (i). It follows that $R_M(\bW_\star)=R_S(\bW_\star)=\bW_\star$. The step~\eqref{eq:raar} then returns $\frac\beta2(\bW_\star+\bW_\star)+(1-\beta)\bW_\star=\bW_\star$.

\emph{Proposition~\ref{prop:fixed}(iv).} For $L=1$ and $\bQ=\bI$, Lemma~\ref{lem:lift}(iii) gives $\A^*\A=N\,\mathrm{Id}$ on $\Sym^N$. Hence $\A^+=\frac1N\A^*$, which gives the stated form of $P_M$. Since $\frac1N\A^*\A(\bW)=\bW$, this form reduces to
\begin{equation*}
  P_M(\bW)=\tfrac1N\A^*\big(\bb\odot\sgn(\A(\bW))\big),
\end{equation*}
so $P_SP_M$ is the back-projection at every $\bW$, rank-one points included. Now let $\frac1N\Aq^*\Aq\neq\mathrm{Id}$. As in item (iii), the exact data give $\bb\odot\sgn(\Aq(\bW_\star))=\Aq(\bW_\star)$. The back-projection map thus sends $\bW_\star$ to $P_S(\bV_\star)$, with $\bV_\star=\frac1N\Aq^*\Aq(\bW_\star)$. By item (i), $\bW_\star$ is a fixed point if and only if $\bW_\star$ is the best rank-one approximation of $\bV_\star$. This condition depends on $\bW_\star$ and fails in general. For example, if $\bV_\star=\varsigma\bW_\star$ with $\varsigma\neq1$, the map returns $\varsigma\bW_\star\neq\bW_\star$. \hfill$\blacksquare$

\emph{Lemma~\ref{lem:prox}.} The skew-symmetric part $\bV-\sym(\bV)$ is orthogonal to $\Sym^B$. Hence, for every $\bW\in\Sym^B$,
\begin{equation*}
  \|\bW-\bV\|_F^2=\|\bW-\sym(\bV)\|_F^2+\|\bV-\sym(\bV)\|_F^2 .
\end{equation*}
The second term does not depend on $\bW$. It therefore suffices to minimize $\frac12\|\bW-\sym(\bV)\|_F^2+\theta\|\bW\|_*$. Over all of $\C^{B\times B}$, the minimizer is the singular value soft-thresholding of $\sym(\bV)$. With the singular value decomposition $\sym(\bV)=\bU\bSigma(\overline\bU)^H$ from item (i), it equals
\begin{equation*}
  \bU\max(\bSigma-\theta\bI,\bzero)(\overline\bU)^H=\bU\max(\bSigma-\theta\bI,\bzero)\bU^\Tg .
\end{equation*}
This matrix is symmetric. It is therefore also the minimizer over $\Sym^B$. \hfill$\blacksquare$

\bibliographystyle{IEEEtran}
\bibliography{refs}

\end{document}

%% file: figures/numbers.tex
\newcommand{\BenchSetFROGxSuccess}{100\%}

\newcommand{\BenchSetPCGPSuccess}{80\%}

\newcommand{\BenchSetTrials}{10}

\newcommand{\BenchSynFROGxMedian}{$9.1\times10^{-8}$}
\newcommand{\BenchSynFROGxSuccess}{90\%}
\newcommand{\BenchSynFailMisfit}{$5.0\times10^{-1}$}
\newcommand{\BenchSynGoodMisfit}{$1.9\times10^{-14}$}
\newcommand{\BenchSynPCGPMedian}{$9.8\times10^{-8}$}
\newcommand{\BenchSynPCGPSuccess}{70\%}
\newcommand{\BenchSynPCGPTime}{1}
\newcommand{\BenchSynTime}{131}
\newcommand{\BenchSynTrials}{10}

\newcommand{\CvxDeltaMax}{0.5}
\newcommand{\CvxFROGxSuccess}{100\%}
\newcommand{\CvxFailCount}{37}
\newcommand{\CvxFailGmin}{1.004}
\newcommand{\CvxGmax}{0.9999}
\newcommand{\CvxGmin}{0.966}

\newcommand{\CvxMedianFROGx}{$2.7\times10^{-9}$}
\newcommand{\CvxMedianP}{$4.2\times10^{-8}$}
\newcommand{\CvxN}{32}
\newcommand{\CvxPulses}{10}

\newcommand{\CvxSuccessCount}{203}
\newcommand{\CvxSuccessSmall}{99\%}
\newcommand{\CvxTangent}{$2.8\times10^{-4}$}

\newcommand{\ExBErr}{$6.1\times10^{-9}$}

\newcommand{\ExErr}{$1.9\times10^{-8}$}

\newcommand{\IncSuccessEight}{40\%}
\newcommand{\IncSuccessFive}{100\%}
\newcommand{\IncSuccessFour}{80\%}
\newcommand{\IncSuccessOne}{90\%}
\newcommand{\IncSuccessSeven}{90\%}
\newcommand{\IncSuccessSix}{90\%}
\newcommand{\IncSuccessThree}{100\%}
\newcommand{\IncSuccessTwo}{100\%}
\newcommand{\IncTrials}{10}
\newcommand{\InjDim}{2080}

\newcommand{\NoiseFortyFROGx}{$4.5\times10^{-3}$}
\newcommand{\NoiseFortyPCGP}{$1.6\times10^{-2}$}

\newcommand{\NoiseTenFROGx}{$9.3\times10^{-2}$}
\newcommand{\NoiseTenPCGP}{$1.6\times10^{-1}$}

\newcommand{\NoiseThirtyFROGx}{$1.4\times10^{-2}$}
\newcommand{\NoiseThirtyPCGP}{$3.5\times10^{-2}$}
\newcommand{\NoiseTrials}{10}

\newcommand{\NoiseTwentyFROGx}{$4.0\times10^{-2}$}
\newcommand{\NoiseTwentyPCGP}{$7.3\times10^{-2}$}
\newcommand{\TBPSetMax}{0.51}
\newcommand{\TBPSetMed}{0.33}
\newcommand{\TBPSetMin}{0.13}
\newcommand{\TBPSynMax}{3.15}
\newcommand{\TBPSynMed}{2.93}
\newcommand{\TBPSynMin}{2.45}

%% file: figures/numbers_short.tex
\renewcommand{\IncSuccessOne}{90\%}
\renewcommand{\IncSuccessTwo}{100\%}
\renewcommand{\IncSuccessThree}{100\%}
\renewcommand{\IncSuccessFour}{80\%}
\renewcommand{\IncSuccessFive}{100\%}
\renewcommand{\IncSuccessSix}{90\%}
\renewcommand{\IncSuccessSeven}{90\%}
\renewcommand{\IncSuccessEight}{40\%}
\renewcommand{\IncTrials}{10}

%% file: figures/tab_injectivity.tex
1 & 16384 & 0 & 2 & $5.0\times10^{-1}$ & $5.6\times10^{-1}$ & $3.1\times10^{-14}$ & $1.6\times10^{-14}$ \\
2 & 8192 & 0 & 2 & $3.5\times10^{-1}$ & $3.9\times10^{-1}$--$4.1\times10^{-1}$ & $2.9\times10^{-1}$ & $1.6\times10^{-14}$ \\
3 & 5504 & 0 & 2 & $2.9\times10^{-1}$ & $3.2\times10^{-1}$ & $4.2\times10^{-1}$ & $7.3\times10^{-10}$ \\
4 & 4096 & 496 & 2 & $2.4\times10^{-1}$ & $2.6\times10^{-1}$ & $5.0\times10^{-1}$ & $2.0\times10^{-14}$ \\
5 & 3328 & 78 & 2 & $2.2\times10^{-1}$ & $2.5\times10^{-1}$ & $5.5\times10^{-1}$ & $1.6\times10^{-14}$ \\
6 & 2816 & 210 & 2 & $2.0\times10^{-1}$ & $2.2\times10^{-1}$ & $5.8\times10^{-1}$ & $1.6\times10^{-14}$ \\
7 & 2432 & 351 & 2 & $1.8\times10^{-1}$ & $2.0\times10^{-1}$ & $6.1\times10^{-1}$ & $1.6\times10^{-14}$ \\
8 & 2048 & 1128 & 2 & $1.4\times10^{-1}$--$1.6\times10^{-1}$ & $1.6\times10^{-1}$--$1.7\times10^{-1}$ & $7.4\times10^{-1}$ & $1.6\times10^{-14}$ \\

%% file: figures/tab_incomplete_short.tex
1 & 16384 & no & $9.1\times10^{-8}$ & 90\% & 0 \\
2 & 8192 & yes & $8.7\times10^{-9}$ & 100\% & 0 \\
3 & 5504 & no & $2.1\times10^{-8}$ & 100\% & 0 \\
4 & 4096 & yes & $4.5\times10^{-8}$ & 80\% & 0 \\
5 & 3328 & no & $5.9\times10^{-8}$ & 100\% & 0 \\
6 & 2816 & yes & $4.6\times10^{-8}$ & 90\% & 0 \\
7 & 2432 & no & $2.6\times10^{-8}$ & 90\% & 0 \\
8 & 2048 & yes & $1.1\times10^{0}$ & 40\% & 4 \\

%% file: refs.bib
@article{bacca2020superres,
	title={Super-resolution phase retrieval from designed coded diffraction patterns},
	author={Bacca, J. and Pinilla, S. and Arguello, H.},
	journal={IEEE Transactions on Image Processing},
	volume={29},
	pages={2598-2609},
	year={2020}
}

@article{bauschke2002,
	title={Phase retrieval, error reduction algorithm, and {F}ienup variants: {A} view from convex optimization},
	author={Bauschke, H. H. and Combettes, P. L. and Luke, D. R.},
	journal={Journal of the Optical Society of America A},
	volume={19},
	number={7},
	pages={1334-1345},
	year={2002}
}

@article{bendory2017uniqueness,
	title={On the uniqueness of {FROG} methods},
	author={Bendory, T. and Sidorenko, P. and Eldar, Y. C.},
	journal={IEEE Signal Processing Letters},
	volume={24},
	number={5},
	pages={722-726},
	year={2017}
}

@article{bendory2018stft,
	title={Non-convex phase retrieval from {STFT} measurements},
	author={Bendory, T. and Eldar, Y. C. and Boumal, N.},
	journal={IEEE Transactions on Information Theory},
	volume={64},
	number={1},
	pages={467-484},
	year={2018}
}

@article{bendory2020blind,
	title={Blind phaseless short-time {F}ourier transform recovery},
	author={Bendory, T. and Edidin, D. and Eldar, Y. C.},
	journal={IEEE Transactions on Information Theory},
	volume={66},
	number={5},
	pages={3232-3241},
	year={2020}
}

@article{bendory2020frog,
	title={On signal reconstruction from {FROG} measurements},
	author={Bendory, T. and Edidin, D. and Eldar, Y. C.},
	journal={Applied and Computational Harmonic Analysis},
	volume={48},
	number={3},
	pages={1030-1044},
	year={2020}
}

@article{candes2013matrixcompletion,
	title={Phase retrieval via matrix completion},
	author={Cand{\`e}s, E. J. and Eldar, Y. C. and Strohmer, T. and Voroninski, V.},
	journal={SIAM Journal on Imaging Sciences},
	volume={6},
	number={1},
	pages={199-225},
	year={2013}
}

@article{candes2013phaselift,
	title={{PhaseLift}: {E}xact and stable signal recovery from magnitude measurements via convex programming},
	author={Cand{\`e}s, E. J. and Strohmer, T. and Voroninski, V.},
	journal={Communications on Pure and Applied Mathematics},
	volume={66},
	number={8},
	pages={1241-1274},
	year={2013}
}

@article{candes2015cdp,
	title={Phase retrieval from coded diffraction patterns},
	author={Cand{\`e}s, E. J. and Li, X. and Soltanolkotabi, M.},
	journal={Applied and Computational Harmonic Analysis},
	volume={39},
	number={2},
	pages={277-299},
	year={2015}
}

@article{delong1994gp,
	title={Pulse retrieval in frequency-resolved optical gating based on the method of generalized projections},
	author={DeLong, K. W. and Fittinghoff, D. N. and Trebino, R. and Kohler, B. and Wilson, K.},
	journal={Optics Letters},
	volume={19},
	number={24},
	pages={2152-2154},
	year={1994}
}

@article{delong1994shg,
	title={Frequency-resolved optical gating with the use of second-harmonic generation},
	author={DeLong, K. W. and Trebino, R. and Hunter, J. and White, W. E.},
	journal={Journal of the Optical Society of America B},
	volume={11},
	number={11},
	pages={2206-2215},
	year={1994}
}

@article{ding2025multigrid,
	title={Multi-grid parallel ptychographic algorithm for frequency-resolved optical gating},
	author={Ding, F. and Zhu, P. and Jafari, R. and Gong, Z. and Yi, Y. and Zhang, X. and Zhang, D. and Ouyang, X. and Xie, X. and Zhu, J. and Trebino, R.},
	journal={Optics Express},
	volume={33},
	number={5},
	pages={9117-9132},
	year={2025}
}

@article{eckart1936,
	title={The approximation of one matrix by another of lower rank},
	author={Eckart, C. and Young, G.},
	journal={Psychometrika},
	volume={1},
	number={3},
	pages={211-218},
	year={1936}
}

@article{escoto2019artifact,
	title={Retrieving the coherent artifact in frequency-resolved optical gating},
	author={Escoto, E. and Jafari, R. and Trebino, R. and Steinmeyer, G.},
	journal={Optics Letters},
	volume={44},
	number={12},
	pages={3142-3145},
	year={2019}
}

@article{geib2019copra,
	title={Common pulse retrieval algorithm: {A} fast and universal method to retrieve ultrashort pulses},
	author={Geib, N. C. and Zilk, M. and Pertsch, T. and Eilenberger, F.},
	journal={Optica},
	volume={6},
	number={4},
	pages={495-505},
	year={2019}
}

@article{gross2017cdp,
	title={Improved recovery guarantees for phase retrieval from coded diffraction patterns},
	author={Gross, D. and Krahmer, F. and Kueng, R.},
	journal={Applied and Computational Harmonic Analysis},
	volume={42},
	number={1},
	pages={37-64},
	year={2017}
}

@article{guerrero2020guarantees,
	title={Phase recovery guarantees from designed coded diffraction patterns in optical imaging},
	author={Guerrero, A. and Pinilla, S. and Arguello, H.},
	journal={IEEE Transactions on Image Processing},
	volume={29},
	pages={5687-5697},
	year={2020}
}

@article{jafari2019pgtg,
	title={Highly reliable frequency-resolved optical gating pulse-retrieval algorithmic approach},
	author={Jafari, R. and Trebino, R.},
	journal={IEEE Journal of Quantum Electronics},
	volume={55},
	number={4},
	pages={8600107},
	year={2019}
}

@article{jafari2019shg,
	title={100\% reliable algorithm for second-harmonic-generation frequency-resolved optical gating},
	author={Jafari, R. and Jones, T. and Trebino, R.},
	journal={Optics Express},
	volume={27},
	number={3},
	pages={2112-2124},
	year={2019}
}

@article{jafari2020noisy,
	title={Extremely robust pulse retrieval from even noisy second-harmonic-generation frequency-resolved optical gating traces},
	author={Jafari, R. and Trebino, R.},
	journal={IEEE Journal of Quantum Electronics},
	volume={56},
	number={1},
	year={2020}
}

@article{jafari2022instability,
	title={Reliable determination of pulse-shape instability in trains of ultrashort laser pulses using frequency-resolved optical gating},
	author={Jafari, R. and Khosravi, S. D. and Trebino, R.},
	journal={Scientific Reports},
	volume={12},
	pages={21006},
	year={2022}
}

@article{jaganathan2016stft,
	title={{STFT} phase retrieval: {U}niqueness guarantees and recovery algorithms},
	author={Jaganathan, K. and Eldar, Y. C. and Hassibi, B.},
	journal={IEEE Journal of Selected Topics in Signal Processing},
	volume={10},
	number={4},
	pages={770-781},
	year={2016}
}

@article{jerez2020detection,
	title={Fast target detection via template matching in compressive phase retrieval},
	author={Jerez, A. and Pinilla, S. and Arguello, H.},
	journal={IEEE Transactions on Computational Imaging},
	volume={6},
	pages={934-944},
	year={2020}
}

@article{kane1993frog,
	title={Characterization of arbitrary femtosecond pulses using frequency-resolved optical gating},
	author={Kane, D. J. and Trebino, R.},
	journal={IEEE Journal of Quantum Electronics},
	volume={29},
	number={2},
	pages={571-579},
	year={1993}
}

@article{kane1999pcgp,
	title={Recent progress toward real-time measurement of ultrashort laser pulses},
	author={Kane, D. J.},
	journal={IEEE Journal of Quantum Electronics},
	volume={35},
	number={4},
	pages={421-431},
	year={1999}
}

@article{kane2008pcgp,
	title={Principal components generalized projections: {A} review},
	author={Kane, D. J.},
	journal={Journal of the Optical Society of America B},
	volume={25},
	number={6},
	pages={A120--A132},
	year={2008}
}

@article{li2013sparse,
	title={Sparse signal recovery from quadratic measurements via convex programming},
	author={Li, X. and Voroninski, V.},
	journal={SIAM Journal on Mathematical Analysis},
	volume={45},
	number={5},
	pages={3019-3033},
	year={2013}
}

@article{luke2005raar,
	title={Relaxed averaged alternating reflections for diffraction imaging},
	author={Luke, D. R.},
	journal={Inverse Problems},
	volume={21},
	number={1},
	pages={37-50},
	year={2005}
}

@article{marquardt1963,
	title={An algorithm for least-squares estimation of nonlinear parameters},
	author={Marquardt, D. W.},
	journal={Journal of the Society for Industrial and Applied Mathematics},
	volume={11},
	number={2},
	pages={431-441},
	year={1963}
}

@article{pinilla2018smoothing,
	title={Phase retrieval algorithm via nonconvex minimization using a smoothing function},
	author={Pinilla, S. and Bacca, J. and Arguello, H.},
	journal={IEEE Transactions on Signal Processing},
	volume={66},
	number={17},
	pages={4574-4584},
	month=sep,
	year={2018}
}

@article{pinilla2019frog,
	title={Frequency-resolved optical gating recovery via smoothing gradient},
	author={Pinilla, S. and Bendory, T. and Eldar, Y. C. and Arguello, H.},
	journal={IEEE Transactions on Signal Processing},
	volume={67},
	number={23},
	pages={6121-6132},
	month=dec,
	year={2019}
}

@article{pinilla2023spm,
	title={Unfolding-aided bootstrapped phase retrieval in optical imaging: {E}xplainable {AI} reveals new imaging frontiers},
	author={Pinilla, S. and Mishra, K. V. and Shevkunov, I. and Soltanalian, M. and Katkovnik, V. and Egiazarian, K.},
	journal={IEEE Signal Processing Magazine},
	volume={40},
	number={2},
	pages={46-60},
	month=mar,
	year={2023}
}

@article{pinilla2024iaae,
	title={Phase retrieval for radar waveform design},
	author={Pinilla, S. and Mishra, K. V. and Sadler, B. M. and Arguello, H.},
	journal={Information and Inference: A Journal of the IMA},
	volume={13},
	number={3},
	note={Art. no. iaae015},
	year={2024}
}

@article{pinilla2025wavemax,
	title={{WaveMax}: {R}adar waveform design via convex maximization of {FrFT} phase retrieval},
	author={Pinilla, S. and Mishra, K. V. and Sadler, B. M.},
	journal={IEEE Transactions on Signal Processing},
	volume={73},
	pages={4092-4107},
	year={2025}
}

@article{recht2010,
	title={Guaranteed minimum-rank solutions of linear matrix equations via nuclear norm minimization},
	author={Recht, B. and Fazel, M. and Parrilo, P. A.},
	journal={SIAM Review},
	volume={52},
	number={3},
	pages={471-501},
	year={2010}
}

@article{shechtman2015,
	title={Phase retrieval with application to optical imaging: {A} contemporary overview},
	author={Shechtman, Y. and Eldar, Y. C. and Cohen, O. and Chapman, H. N. and Miao, J. and Segev, M.},
	journal={IEEE Signal Processing Magazine},
	volume={32},
	number={3},
	pages={87-109},
	month=may,
	year={2015}
}

@article{sidorenko2016ptych,
	title={Ptychographic reconstruction algorithm for frequency-resolved optical gating: {S}uper-resolution and supreme robustness},
	author={Sidorenko, P. and Lahav, O. and Avnat, Z. and Cohen, O.},
	journal={Optica},
	volume={3},
	number={12},
	pages={1320-1330},
	year={2016}
}

@article{trebino1997rsi,
	title={Measuring ultrashort laser pulses in the time-frequency domain using frequency-resolved optical gating},
	author={Trebino, R. and DeLong, K. W. and Fittinghoff, D. N. and Sweetser, J. N. and Krumb{\"u}gel, M. A. and Richman, B. A. and Kane, D. J.},
	journal={Review of Scientific Instruments},
	volume={68},
	number={9},
	pages={3277-3295},
	year={1997}
}

@article{trebino2020reliable,
	title={Highly reliable measurement of ultrashort laser pulses},
	author={Trebino, R. and Jafari, R. and Akturk, S. A. and Bowlan, P. and Guang, Z. and Zhu, P. and Escoto, E. and Steinmeyer, G.},
	journal={Journal of Applied Physics},
	volume={128},
	number={17},
	pages={171103},
	year={2020}
}

@article{waldspurger2015phasecut,
	title={Phase recovery, {MaxCut} and complex semidefinite programming},
	author={Waldspurger, I. and d'Aspremont, A. and Mallat, S.},
	journal={Mathematical Programming},
	volume={149},
	number={1--2},
	pages={47-81},
	year={2015}
}

@inproceedings{pinilla2018ssp,
	title={A smoothing stochastic phase retrieval algorithm for solving random quadratic systems},
	author={Pinilla, S. and Bacca, J. and Tourneret, J.-Y. and Arguello, H.},
	booktitle={IEEE Statistical Signal Processing Workshop},
	pages={278-282},
	year={2018}
}

@inproceedings{pinilla2021asilomar,
	title={Non-convex recovery from phaseless low-resolution blind deconvolution measurements using noisy masked patterns},
	author={Pinilla, S. and Mishra, K. V. and Sadler, B. M.},
	booktitle={55th Asilomar Conference on Signals, Systems, and Computers},
	pages={876-880},
	year={2021}
}

@inproceedings{pinilla2021wavemax,
	title={{WaveMax}: {FrFT}-based convex phase retrieval for radar waveform design},
	author={Pinilla, S. and Mishra, K. V. and Sadler, B. M.},
	booktitle={IEEE International Symposium on Information Theory},
	pages={2387-2392},
	year={2021}
}

@inproceedings{pinilla2023bispectrum,
	title={Unique bispectrum inversion for signals with finite spectral/temporal support},
	author={Pinilla, S. and Mishra, K. V. and Sadler, B. M.},
	booktitle={IEEE International Conference on Acoustics, Speech and Signal Processing},
	pages={1-5},
	year={2023}
}

@inproceedings{pinilla2024invex,
	title={Global optimality for non-linear constrained restoration problems via invexity},
	author={Pinilla, S. and Thiyagalingam, J.},
	booktitle={International Conference on Learning Representations},
	year={2024}
}

@book{horn2013,
	title={Matrix Analysis},
	author={Horn, R. A. and Johnson, C. R.},
	edition={2nd},
	publisher={Cambridge University Press},
	address={Cambridge, U.K.},
	year={2013}
}

@book{trebino2000book,
	title={Frequency-Resolved Optical Gating: {T}he Measurement of Ultrashort Laser Pulses},
	author={Trebino, R.},
	publisher={Springer},
	address={Boston, MA, USA},
	year={2000}
}

@misc{frogx,
	title={convex{FROG}: {C}onvex phase retrieval for frequency-resolved optical gating},
	author={Pinilla, S.},
	year={2026},
	url={https://github.com/samuelpinilla/convexFROG}
}

@misc{invexapi,
	title={invexapi: {O}perators, losses and solvers for structured inverse problems},
	author={Pinilla, S.},
	year={2026},
	url={https://github.com/samuelpinilla/invexapi}
}
